\documentclass[12pt,reqno]{amsart}
\usepackage[left=1in,right=1in,bottom=1in,top=1in]{geometry}
\usepackage{graphicx} 
\usepackage{amsaddr}
\usepackage[misc]{ifsym}
\usepackage{amsmath,amsfonts,amsthm,amssymb,tikz-cd,hyperref, mathrsfs}
\usepackage{tikz}
\usepackage{ytableau}
\usepackage{graphicx,fontawesome}
\usetikzlibrary{positioning,arrows.meta}
\usepackage{mathtools}
\usepackage{mathabx}
\usepackage{nicematrix}
\usepackage{caption}
\usepackage{stmaryrd}
\usepackage{multirow}
\usepackage{longtable}
\usepackage{cellspace}
\usepackage{extarrows}
\usepackage{comment}
\usepackage{xcolor}
\usepackage[dvipsnames]{xcolor}
\hypersetup{
  colorlinks = true,
  linkcolor  = RoyalBlue,
  urlcolor = RoyalBlue,
  citecolor = RoyalBlue,
  linkbordercolor = {white},
  urlbordercolor = {white},
  citebordercolor = {white}
}
\usepackage[backend=biber,style=alphabetic,sorting=nyt,  maxbibnames=4,maxalphanames=4]{biblatex}

\DeclareLabelalphaTemplate{
    \labelelement{
        \field[final]{shorthand}
        \field{label}
        \field[strwidth=1,strside=left]{labelname}
    }
    \labelelement{
        \field[strwidth=2,strside=right]{year}
    }
}

\usepackage[normalem]{ulem}
\usepackage[depth=3]{bookmark}
\usepackage{cleveref}
\usepackage[shortlabels,inline]{enumitem}
\allowdisplaybreaks

\newtheorem{theorem}{Theorem}[section]
\newtheorem{proposition}[theorem]{Proposition}
\newtheorem{lemma}[theorem]{Lemma}
\newtheorem{corollary}[theorem]{Corollary}

\theoremstyle{definition}
\newtheorem*{theorem*}{Theorem}
\newtheorem{example}[theorem]{Example}
\newtheorem{definition}[theorem]{Definition}

\newtheorem{remark}[theorem]{Remark}

\numberwithin{equation}{section}
\DeclareMathOperator{\pt}{pt}

\DeclareMathOperator{\Mat}{Mat}

\DeclareMathOperator{\GL}{GL}

\DeclareMathOperator{\SL}{SL}

\DeclareMathOperator{\tr}{tr}
\DeclareMathOperator{\id}{id}

\DeclareMathOperator{\gr}{gr}
\DeclareMathOperator{\Supp}{Supp}

\DeclareMathOperator{\AV}{AV}

\DeclareMathOperator{\Ad}{Ad}

\DeclareMathOperator{\diag}{diag}
\DeclareMathOperator{\reg}{reg}

\DeclareMathOperator{\codim}{codim}
\DeclareMathOperator{\Spec}{Spec}
\DeclareMathOperator{\Proj}{Proj}
\DeclareMathOperator{\im}{im}
\DeclareMathOperator{\HC}{HC}
\DeclareMathOperator{\LS}{LS}
\DeclareMathOperator{\Hom}{Hom}

\DeclareMathOperator{\End}{End}

\DeclareMathOperator{\Sing}{Sing}

\DeclareMathOperator{\col}{col}
\DeclareMathOperator{\row}{row}
\DeclareMathAlphabet{\mb}{U}{bbold}{m}{n}

\DeclareCaptionType{mtable}[Picture][Pictures]
\crefname{mtable}{picture}{pictures}
\Crefname{mtable}{Picture}{Pictures}

\newcommand{\la}{\leftarrow}
\newcommand{\gitquo}{/\!/}

\newcommand{\bO}{\overline{\mathbb{O}}}
\newcommand{\hA}{\mathcal{A}}
\newcommand{\hI}{\mathcal{I}}

\newcommand{\hM}{\mathfrak{M}}

\newcommand{\N}{\mathcal{N}}

\newcommand{\hg}{\mathfrak{g}}
\newcommand{\hk}{\mathfrak{k}}
\newcommand{\hp}{\mathfrak{p}}

\newcommand{\tA}{\text{A}}

\newcommand{\C}{\mathbb{C}}
\newcommand{\R}{\mathbb{R}}
\newcommand{\Z}{\mathbb{Z}}
\newcommand{\pr}{\mathbb{P}}

\newcommand{\OO}{\mathbb{O}}

\newcommand{\gl}{\mathfrak{gl}}

\newcommand{\dv}{\ddot{v}}
\newcommand{\cv}{\check{v}}
\newcommand{\dw}{\ddot{w}}
\newcommand{\cw}{\check{w}}

\newcommand{\bmu}{\boldsymbol{\mu}}
\newcommand{\dmu}{\ddot{\mu}}
\newcommand{\cmu}{\check{\mu}}
\newcommand{\dvarepsilon}{\ddot{\varepsilon}}
\newcommand{\cvarepsilon}{\check{\varepsilon}}
\newcommand{\depsilon}{\ddot{\epsilon}}

\newcommand{\dlambda}{\ddot{\lambda}}
\newcommand{\clambda}{\check{\lambda}}

\renewcommand{\sl}{\mathfrak{sl}}

\newcommand{\minus}{\scalebox{0.75}[1.0]{$-$}}

\DeclareMathSymbol{\sminus}{\mathbin}{AMSa}{"39}

\newcommand{\RMN}[1]{%
\textup{\uppercase\expandafter{\romannumeral#1}}%
}
\newcommand{\rmn}[1]{%
\textup{\lowercase\expandafter{\romannumeral#1}}%
}

\makeatletter
\newcommand*{\RNum}{} 
\let\RNum\@Roman      
\makeatother

\definecolor{mygreen}{RGB}{66,165,81}
\definecolor{mydarkgreen}{RGB}{3,102,7}
\definecolor{mydarkblue}{RGB}{0,0,139}
\definecolor{mypurple}{RGB}{162,25,200}
\definecolor{darkpurple}{RGB}{51,0,102}
\definecolor{lightpurple}{RGB}{240,238,253}

\begin{document}

\title[Codimension--$4$  singularities in nilpotent orbit closures and symmetric pairs]{Codimension--$4$ singularities in nilpotent orbit closures and the symmetric pair $(\mathfrak{gl}_{p+q},\mathfrak{gl}_p+\mathfrak{gl}_q)$}
\author{Mengwei Hu}

\begin{abstract}
We give a combinatorial classification of codimension-$4$ nilpotent degenerations in type A up to simultaneous row and column removal. We establish signed row and column removal operations that induce isomorphisms between the fixed-point loci of anti-Poisson involutions associated with the symmetric pair $(\mathfrak{gl}_{p+q},\mathfrak{gl}_p+\mathfrak{gl}_q)$. For the family $\lambda=(m,n)>\mu=(m-1,n,1)$, we obtain an explicit determinantal presentation of the Mirkovi{\'c}--Vybornov nilpotent transverse slice and classify its fixed-point loci, including their irreducible components and intersections. Signed removal extends this description to compatible degenerations that reduce to this family. These fixed-point loci are relevant to the associated varieties of Harish-Chandra modules under restriction to quantized slices.

\end{abstract}

\maketitle
\tableofcontents

\section{Introduction}
\subsection{Overview}\label{overview}
Let $\hg=\gl_N(\C)$. The goal of this paper is to study codimension-$4$ singularities in nilpotent orbit closures in type A and their fixed-point loci under anti-Poisson involutions arising from Lie algebra inner involutions.

The nilpotent orbits in $\hg$ are parametrized by partitions $\lambda\vdash N$. Let $\OO_{\lambda},\OO_{\mu}$ be nilpotent orbits corresponding to partitions $\lambda,\mu$ respectively such that $\OO_{\mu}\subset\bO_{\lambda}\setminus\OO_{\lambda}$. Let $T_{\mu}$ be the Mirkovi{\'c}--Vybornov slice to $e_{\mu}\in\OO_{\mu}$ in $\hg$, a transverse slice studied in \cite[\S 3.2.3]{MVComparison}. The slice $T_\mu$ has the same transversality property as the Slodowy slice, but admits a simpler presentation. Consider the \emph{nilpotent transverse slice} 
\[
T_{\lambda,\mu}:=T_{\mu}\cap\bO_{\lambda}.
\]
The singularities $\Sing(e_\mu,T_{\lambda,\mu})$ and $\Sing(e_\mu,\bO_\lambda)$ are smoothly equivalent \cite[Lemma 4.1]{KPminimalGLn}. 

Let $\sigma\colon\hg\to\hg$ be a Lie algebra involution. We have a decomposition $\hg=\hk\oplus\hp$, where $\hk$ and $\hp$ are the $(+1)$- and $(-1)$-eigenspaces of $\sigma$, respectively. The pair $(\hg,\hk)$ is called a \textit{symmetric pair}. Set $\theta:=-\sigma$; then $\theta$ is an anti-Poisson involution of $\hg$. In this paper, we focus on the Lie algebra inner involution
\[
    \sigma=\Ad\big(\diag\{I_p,-I_q\}\big),\ p+q=N.
\]
The associated symmetric pair is $(\gl_{p+q}(\C),(\gl_p(\C)\oplus\gl_q(\C))$. We have $T_{\lambda,\mu}^{\theta}=T_{\mu}\cap\bO_{\lambda}\cap\hp$.

The nilpotent orbit $\OO_\lambda$ and its closure $\bO_\lambda$, is preserved by every Lie algebra automorphism of $\hg$, as they are determined by the type of the Jordan normal form. Further assume $e_{\mu}\in\OO_{\mu}\cap\hp$, i.e., $\theta(e_{\mu})=e_{\mu}$, then the slice $T_\mu$ and hence $T_{\lambda,\mu}$ are preserved by $\theta$. 

We focus on the situation when $\dim T_{\lambda,\mu}=\codim_{\C}(\OO_{\mu},\bO_{\lambda})=4$. We classify the slice $T_{\lambda,\mu}$ up to simultaneous row and column removal and establish signed versions of these operations for the corresponding fixed-point loci $T_{\lambda,\mu}^{\theta}$. For the family $(m,n)>(m-1,n,1)$, we give an explicit determinantal presentation of the slice and describe the fixed-point loci, including irreducible components and intersections. The signed removal results extend this description to compatible degenerations that reduce to this family.

\subsection{Main results}
Let $G=\GL_N(\C)$ and $K=\GL_p(\C)\times\GL_q(\C)\subset G$. Nilpotent $K$-orbits in $\hp$ are parametrized by signed Young diagrams of signature $(p,q)$. (For a review on signed Young diagrams; see \Cref{signedYoungreview}.) We write $\bmu=(\mu,\epsilon)$ for the signed Young diagram of shape $\mu$ whose signs in the first column are given by $\epsilon$, from which we can recover an anti-Poisson involution $\theta_{\epsilon}$ satisfying $\theta_{\epsilon}(e)$; see \eqref{sigmadef}. The first result is about signed row and column removal.
\begin{proposition}[\Cref{signediso}]
    If the triple $(\lambda',\mu',\theta_{\epsilon'})$ is obtained from $(\lambda,\mu,\theta_{\epsilon})$ through compatible signed row and column removal, then $T_{\lambda,\mu}^{\theta}\simeq T_{\lambda',\mu'}^{\theta'}$.
\end{proposition}

The next result is a combinatorial classification of nilpotent transverse slice $T_{\lambda,\mu}$ in dimension $4$.
\begin{proposition}[\Cref{codim4threecases}]\label[proposition]{introthreecases}
   A pair $\lambda>\mu$ with $\dim T_{\lambda,\mu}=4$, after removing common rows or initial columns, falls into one of the following families.
    \begin{enumerate}
      \item $(n)>(n-2,2),\ n\geq 4$.
      \item $(m,n)>(m-1,n,1),\ m\geq n+1\geq 2$.
      \item $(m,n,k)>(m-1,n+1,k-1,1),\ m-2\geq n\geq k\geq 2$. In this case, $T_{\lambda,\mu}\simeq \tA_{k-1}\times \tA_{m-n-1}$, a product of Kleinian singularities.
    \end{enumerate}
\end{proposition}

For the first family, Sekiguchi studied the corresponding Slodowy fixed-point slices
\cite[Tables~IV and~V]{Sekiguchi}. For the third family, the product decomposition reduces the fixed-point calculation to the Kleinian singularity case \cite[Corollary~3.13]{Hulift}; see \Cref{threecasesremark}.
We therefore focus on the second family of degenerations, $\lambda=(m,n)>\mu=(m-1,n,1)$. The smallest case in this family, $(m,n)=(2,1)$, corresponds to $\overline{\OO_{\min}}(\sl_3)$, the minimal nilpotent orbit closure in $\sl_3(\C)$.


Consider the Mirkovi{\'c}–Vybornov isomorphism in \cite[Theorem 5.2]{MVComparison},
\begin{equation*}\label{MVybisointro}
\varphi\colon\hM_0(v,w)\xrightarrow{\sim}T_{\lambda,\mu}, 
\end{equation*}
identifying the nilpotent transverse slice with a Nakajima quiver variety. Using this identification, we give an explicit description of the coordinate ring of $T_{\lambda,\mu}$, whose generators are given by  functions associated with paths between the framing spaces.


\begin{proposition}[\Cref{invariantring}]\label[proposition]{invariantringintro}
For the family $\lambda=(m,n)>\mu=(m-1,n,1)$, we have
   \[
    T_{\lambda,\mu}\simeq\hM_0(v,w)\simeq\Spec\C[x_1,x_2,x_3,y_1,y_2,y_3,z_1,z_2]/I_2(M_{\lambda,\mu}),
   \]
   where \begin{equation}\label{Mintrodef}
    M_{\lambda,\mu}=\begin{pmatrix}
        z_1^{n}&y_1&y_3\\
        x_1&-(z_1+z_2)&y_2\\
        x_3&x_2&(-1)^{m-n-1}z_2^{m-n}
      \end{pmatrix},
\end{equation}
and $I_2(M_{\lambda,\mu})$ is the ideal generated by the $2\times2$ minors of $M_{\lambda,\mu}$.
\end{proposition}

We note that Lewis and Shlykov \cite{quiverdim4} classified all affine $4$-dimensional Nakajima quiver varieties, but not all of them arise as the nilpotent transverse slices $T_{\lambda,\mu}$ listed in \Cref{introthreecases}. The determinantal presentation in \Cref{invariantringintro} also occurs in Nagaoka's classification of affine hypertoric varieties in dimension $4$ \cite[Theorem 1.4]{Nagaokahypertoric}. We give a direct proof in the framework of Nakajima quiver varieties. The identification of the generators with explicit quiver-path functions allows us to determine the induced $\theta$-action on the generators. 



\begin{theorem}[\Cref{mainthm}]\label{intromainthm}
There exists an involution on the representation space of quivers $\Theta\colon M(v,w)\to M(v,w)$ that descends to an anti-Poisson involution $\theta_Q\colon\hM_0(v,w)\to\hM_0(v,w)$. Moreover,
\begin{equation*}\label{introequivariant}
\varphi\circ\theta_Q=\theta\circ\varphi,
\end{equation*}
where $\varphi$ is the Mirković–Vybornov isomorphism.
\end{theorem}

Combining \Cref{invariantringintro} and \Cref{intromainthm} gives the description of the (scheme-theoretic) fixed point locus $T_{\lambda,\mu}^{\theta}$. Recall the matrix $M_{\lambda,\mu}$ defined in \eqref{Mintrodef}. Set
\begin{equation*}
    \bar{M}_{\lambda,\mu}=M_{\lambda,\mu}\big|_{z_1=z_2=0}=\begin{pmatrix}
        0&y_1&y_3\\
        x_1&0&y_2\\
        x_3&x_2&0
      \end{pmatrix}.
\end{equation*}

\begin{proposition}[\Cref{fixedptring}]
Let $\lambda=(m,n)>\mu=(m-1,n,1)$. Let $\bmu=(\mu,\epsilon)$ be a signed Young diagram with $\epsilon=(\epsilon_3,\epsilon_2,\epsilon_1),\ \epsilon_i\in\{1,-1\}$, and $\theta$ the associated involution. Then we have
\begin{equation*}
    T_{\lambda,\mu}^{\theta}=\Spec\C[x_1,x_2,x_3,y_1,y_2,y_3]/(I_2(\bar{M}_{\lambda,\mu}),J),
\end{equation*}
where
\begin{equation*}
J=\begin{pmatrix}
    \big(1-(-1)^n\epsilon_1\epsilon_2\big)x_1, & (1+\epsilon_1\epsilon_2)y_1 \\
    \big(1-(-1)^{m-n}\epsilon_2\epsilon_3\big)x_2, & (1+\epsilon_2\epsilon_3)y_2 \\
    \big(1-(-1)^{m-1}\epsilon_1\epsilon_3\big)x_3, & (1+\epsilon_1\epsilon_3)y_3
\end{pmatrix}
\end{equation*}
\end{proposition}

Depending on the parities of $m,n$ and the signs $\epsilon_1,\epsilon_2,\epsilon_3$, the fixed-point loci $T_{\lambda,\mu}^{\theta}$ is isomorphic to one of the following; see \Cref{fixedlocitable}.
\begin{itemize}[leftmargin=1.5em]
    \item $\pt=\Spec\C$.
    \item $\C^2=\Spec\C[x,y]$.
    \item $\Spec R_1=\Spec\C[x,y]/(xy)$, the union of two affine lines meeting at a point.
    \item $\Spec R_2=\Spec\C[x,y,z,u]/(x,y)(z,u)$, the union of two affine planes meeting at a point.
    \item $\Spec R_3=\Spec\C[x,y,z,u]/(xy,xz,yz,uz)$, the union of two affine planes and one affine line.
    \item $\Spec R_4=\Spec \C[x,y,z,u]/(xu,yz,zu)$, the union of three affine planes.
\end{itemize}

\subsection{Motivation} The study of the fixed-point loci $T_{\lambda,\mu}^{\theta}$ is motivated by analyzing the associated varieties of Harish-Chandra modules. For the motivation section, we work with $\hg=\sl_N(\C)$, $G=\SL_N(\C)$, and $K=S(\GL_p(\C)\times\GL_q(\C))$, where $p+q=N$. (In the rest of the paper, we still have $\hg=\gl_N(\C)$.) We identify $\hg^*$ with $\hg$ using the trace form. 



Let $U(\hg)$ be the universal enveloping algebra of $\hg$, equipped with the PBW filtration. A \emph{Harish-Chandra} (shortly HC) $(\hg,K)$-module is a finitely generated $U(\hg)$-module $M$ such that $\hk$ acts locally finitely and the action of $\hk$ integrates to that of $K$. A \emph{good} filtration on  $M$ is a $K$-stable filtration that is compatible with the filtration on $U(\hg)$ and such that $\gr M$ is finitely generated over $\gr U(\hg)$. We define the \emph{associated variety} $\AV(M):=\Supp(\gr M)$ for $K$-stable good filtrations on $M$. Note that $\AV(M)$ is independent of the choice of the good filtration \cite[\S 2]{Vogan}. 

Let $\OO\subset\hg$ be a nilpotent orbit, and let $\hA_0$ be the canonical quantization of $\C[\OO]$. The kernel of the quantum comoment map, $\hI_0(\OO):=\ker\big(U(\hg)\to\hA_0\big)$ is the associated \emph{unipotent ideal}, in the terminology of \cite[\S 1.3]{LLDunipotent}. This ideal is maximal \cite[Theorem 5.0.1]{MBMalgebra}. Let $M$ be an irreducible HC $(\hg,K)$-module annihilated by $\hI_0(\OO)$. Then $\AV(M)\subset\bO\cap\hp$. Assume further that 
\begin{equation}\label{codim4boundary}
    \codim_{\C}(\bO\setminus\OO,\bO)\geqslant 4.
\end{equation}
A result by Vogan states that the associated variety $\AV(M)$ is irreducible and hence is the closure of a single $K$-orbit $\OO_{K}$ in $\OO\cap\hp=\OO^{
\theta
}$ \cite[Theorem 4.6]{Vogan}.

Under the codimension assumption \eqref{codim4boundary}, Losev and Yu classified irreducible HC $(\hg,K)$-modules annihilated by $\hI_0(\OO)$ with associated variety $\bO_K$ in terms of irreducible strongly $K$-equivariant local systems on $\OO_K$ with half-canonical twist \cite[Theorem~1.3.1]{LosevYu}.  Davis and Mason-Brown prove that these unipotent HC $(\hg,K)$-modules are unitary using mixed Hodge modules \cite[Theorem 1.4]{DMB25}. Let $\chi\in\OO_K$ and $K_Q$ be the reductive part of the stabilizer $K_\chi$. Losev--Yu's construction uses the fully faithful restriction functor
\cite[Proposition~5.5.1]{LosevYu}
\begin{equation}\label{daggerintro}
    \bullet_{\dagger,\chi}\colon \HC_{\bO_K}(\hA_0,K)\to\LS_{K,\frac{1}{2}\omega}(\OO_K)
\end{equation}
sending an HC module $M$ to the (one-half canonical) twisted local system $(\gr M)|_{\OO_K}$. They analyzed the image of the restriction functor \eqref{daggerintro} through local quantization conditions on  transverse slices to codimension-$4$ boundary $G$-orbits \cite[Proposition~6.4.1]{LosevYu}. 

In type A, under \eqref{codim4boundary}, the codimension-$4$ boundary slices are isomorphic to $\overline{\OO_{\min}}(\sl_3)$, which has a unique singular point at $0$ and admits a symplectic resolution 
\begin{equation*}\label{Ominsl3sym}
  T^*\pr^2\to\overline{\OO_{\min}}(\sl_3).
\end{equation*}
Losev and Yu construct the corresponding local HC modules using global sections of equivariant twisted $\mathcal D$-modules on $\mathbb P^2$. For the anti-Poisson involution $\theta$ associated with the symmetric pair $(\sl_3,\gl_2)$, the relevant twisted local systems on $\OO_{\min,K}(\sl_3)\subset\OO_{\min}^{\theta}(\sl_3)$ are strongly quantizable \cite[Lemma 7.4.1]{LosevYu}. 


This raises the question of extending these methods to selected nilpotent orbits with codimension-$2$ boundary. The corresponding codimension-$4$ slices may contain codimension-$2$ symplectic leaves. For $\OO=\OO_{\lambda}$, understanding the  fixed-point loci
\[ T_{\lambda,\mu}^{\theta}=T_\mu\cap\bO_\lambda\cap\hp\supset T_{\mu}\cap AV(M),
\]
including its irreducible components and their intersections, provides geometric input for the resulting local quantization and extension problems.

\subsection{Structure of the paper} \Cref{MVybreview} reviews the Mirković–Vybornov isomorphism. In \Cref{codim4combinatorial}, we classify codimension-$4$ nilpotent degenerations up to row and column removal. \Cref{signed} establishes the corresponding signed row and column removal operations for the fixed-point locus $T_{\lambda,\mu}^{\theta}$. In \Cref{invariantringsection}, we give a determinantal presentation for the coordinate ring of $T_{\lambda,\mu}$ for the family $\lambda=(m,n)>\mu=(m-1,n,1)$. In \Cref{AIIIinvolution}, we construct a compatible quiver involution and classify the fixed-point loci.

\subsection*{Acknowledgements}
The author would like to thank Ivan Losev for introducing her to the problem and for many enlightening discussions. The author also thanks Yiqiang Li for stimulating discussions at the ICM 2026, Do Kien Hoang for writing code to compute some preliminary cases, and Shiyixin Liang for insightful conversations. Part of this work was supported by the National Science Foundation under grant DMS-2001139.

\subsection*{AI usage} The author used ChatGPT for literature searches, proofreading, as well as for assistance with TikZ diagrams. Beyond these tasks, ChatGPT suggested the statement of \Cref{Ruvlemma} and brought \cite{Nagaokahypertoric} to our attention.

\section{Review of the Mirkovi{\'c}--Vybornov isomorphism}\label{MVybreview}

Throughout, let $\mathfrak{g}=\gl_N(\C)$ and $G=\GL_N(\C)$. The nilpotent $G$-orbits in $\hg$ are parametrized by partitions $\lambda\vdash N$. We write $\OO_{\lambda}$ for the corresponding orbit and $\bO_{\lambda}$ for its closure. 

For two partitions $\lambda=(\lambda_1,\cdots,\lambda_s)$ and $\mu=(\mu_1,\cdots,\mu_r)$. We define $\lambda\geq\mu$ if and only if 
\[
\sum_{i=1}^j\lambda_i\geq \sum_{i=1}^j\mu_i.
\]
In other words, $\lambda\geq\mu$ if and only if $\mu$ can be obtained from $\lambda$ by moving boxes down columns or rows. By \cite[Proposition 1.3~a)]{KPminimalGLn}, $\lambda\geq\mu$ if and only if $\OO_{\mu}\subseteq\bO_{\lambda}$.

Following \cite{MVComparison}, we review Mirkovi{\'c}--Vybornov isomorphism in this section, which identifies nilpotent transverse slice with quiver varieties of type A; see \Cref{MVisothm}.



\subsection{Quiver varieties of type A}\label{typeAquiversubsection}
We start with the Dynkin quiver $(I, \Omega)$ of type A$_{m}$ with vertices $I=\{1,\cdots, m\}$ and the arrows $\Omega$ given by $1\to 2\to\cdots \to m$. Let $V=(V_i)_{i\in I}$ be a collection of finite-dimensional vector spaces corresponding to the vertices. The dimension of $V$ is a row vector
\[
v=(v_1,\cdots,v_{m}) \in \Z^{m}_{\geqslant 0}.
\]

For two collections of vector spaces $V$ and $W$ with $v=\dim V,\ w=\dim W$, we can consider the \textit{framed representations} of the quiver $Q$.
\[
R(Q,v,w):=\bigoplus_{i=1}^{m-1}\Hom(V_i,V_{i+1})\oplus\bigoplus_{i=1}^m\Hom(W_i,V_i).
\]

Next, we consider the doubled quiver $\bar{Q}=(I,\bar{\Omega})$, where $\bar{\Omega}=\Omega\sqcup\Omega^*$, and $\Omega\xrightarrow[]{\sim}\Omega^*$, is the reversal of the orientation by sending an arrow to its opposite. The space of framed representations of the doubled quiver $\bar{Q}$ is
\begin{equation}\label{quiverrepdef}
    M(v,w):=\bigoplus_{i=1}^{m-1}\big(\Hom(V_i,V_{i+1})\oplus\Hom(V_{i+1},V_{i})\big)\oplus\bigoplus_{i=1}^{m}\Hom(W_i,V_i)\oplus\bigoplus_{i=1}^{m}\Hom(V_i,W_i).
\end{equation}
An element of $M(v,w)$ can be considered as a quadruple $(a,b,p,q)$ with
\begin{equation*}
    \begin{aligned}
        a=(a_i)_{1\leq i\leq m-1}\in\bigoplus_{i=1}^{m-1}\Hom(V_i,V_{i+1}),&\qquad b=(b_i)_{1\leq i\leq m-1}\in\bigoplus_{i=1}^{m-1}\Hom(V_{i+1},V_i), \\
        p=(p_i)_{1\leq i\leq m}\in\bigoplus_{i=1}^{m}\Hom(W_i,V_i),&\qquad q=(q_i)_{1\leq i\leq m}\in\bigoplus_{i=1}^{m}\Hom(V_i,W_i).
    \end{aligned}
\end{equation*}
We have $M(v,w)\simeq T^*R(Q,v,w)$ by identifying $\Hom_{\C}(V_i,V_j)^*$ with $\Hom_{\C}(V_j,V_i)$ via the trace form $(A,B):=\tr(AB)$. Then the cotangent bundle $M(v,w)$ is naturally endowed with a symplectic form
\begin{equation}\label{quiversymform}
  \omega((a,b,p,q),(a',b',p',q'))=\sum_{i=1}^{m-1}\big(\tr(a_ib'_i)-\tr(b_ia'_i)\big)+\sum_{i=1}^m\tr(p_iq'_i-p'_iq_i),
\end{equation}
where $(a,b,p,q),(a',b',p',q')$ are regarded as tangent vectors. Set $\GL(v):=\prod_{i\in I}\GL(V_i)$ and $\gl(v):=\prod_{i\in I}\gl(V_i)$. An element $g=(g_i)_{i\in I}\in\GL(v)$ acts on the symplectic vector space $M(v,w)$ via
\begin{equation*}\label{actionquadruple}
    g\cdot (a,b,p,q)=(g_{i+1}a_ig_i^{-1},g_{i}b_ig_{i+1}^{-1},g_ip_i,q_ig_i^{-1})_{i\in I}.
\end{equation*}
The $\GL(v)$-action on $M(v,w)$ preserves the symplectic form $\omega$ in \eqref{quiversymform}, and is Hamiltonian. We can consider the corresponding moment map $\Lambda=(\Lambda_i)_{i\in I}\colon M(v,w)\to\gl(v)$, where
\begin{equation}\label{momentmap1}
\Lambda_i(a,b,p,q)=a_{i-1}b_{i-1}-b_ia_i+p_iq_i,\ i\in I.
\end{equation}
We assume $a_0=b_0=a_m=b_m=0$ if needed.

The equation $\Lambda=0$ is also called the ``ADHM equation'', referring to Atiyah-Drinfeld-Hitchin-Manin. In this paper, we mainly focus on the zero fiber of the moment map $\Lambda^{-1}(0)$. We denote 
\begin{equation}\label{m0def}
\hM_{0}(v,w):=\Lambda^{-1}(0)\gitquo\GL(v)=\Spec\C[\Lambda^{-1}(0)]^{\GL(v)}.
\end{equation}
We write $[a,b,p,q]$ for the image of $(a,b,p,q)\in\Lambda^{-1}(0)$ in $\hM_0(v,w)$. We choose a generic character $\eta=(-1,\cdots,-1)\colon\GL(v)\to\C^*$. Then a quadruple $(a,b,p,q)$ is $\eta$-(semi-)stable if for any $I$-graded subspace $V'\subset V$ preserved by $a$ and $b$ and containing $\im(p)$, we have $V'=V$. We consider the GIT quotient
\begin{equation*}
    \hM_{0}^{\eta}(v,w):=\Lambda^{-1}(0)\gitquo^{\eta}\GL(v)=\Proj\bigoplus_{n\geqslant 0}\C[\Lambda^{-1}(0)]^{\GL(v),n\eta}.
\end{equation*}
There is a projective morphism
\begin{equation}\label{pimap}
    \pi\colon \hM_{0}^{\eta}(v,w)\to \hM_{0}(v,w).
\end{equation}
Set
\begin{equation}\label{m1def}
    \hM_{1}(v,w):\stackrel{\text{def}}{=}\text{Im}(\pi)\subset \hM_{0}(v,w).
\end{equation}

Let $\Lambda^{-1}(0)^{\reg}$ denote the locus in $\Lambda^{-1}(0)$ with closed $\GL(v)$-orbit and trivial stabilizer.
Let $\hM_0(v,w)^{\reg}$ denote the quotient of $\Lambda^{-1}(0)^{\reg}$ by $\GL(v)$.

\begin{remark}(\cite[\S 10]{MVComparison},~\cite[Remark 10]{Maffei})\label{m1m0compare}
The inclusion $\hM_{1}(v,w)\subset\hM_{0}(v,w)$ could be strict. However, when $\hM_{0}(v,w)^{\reg}\neq\varnothing$, which is equivalent to 
   \begin{equation}\label{m1m0equal}
       v_{i+1}+v_{i-1}+w_i-2v_i\geq 0,
   \end{equation}
   the morphism \eqref{pimap} is a resolution of singularities, thus $\hM_{1}(v,w)=\hM_{0}(v,w)$.
\end{remark}

\subsection{Generators of $\C[\hM_0(v,w)]$}

Following \cite[\S 2.1]{MVComparison}, for any $j\geq i$, we define
\begin{equation}\label{bootpathdef}
    p_{i\la j}:\stackrel{\text{def}}{=}b_{i}\cdots b_{j-1}p_j\colon W_j \to V_i \quad \text{and} \quad q_{j\la i}:\stackrel{\text{def}}{=}q_ja_{j-1}\cdots a_i\colon V_i \to W_j
\end{equation}

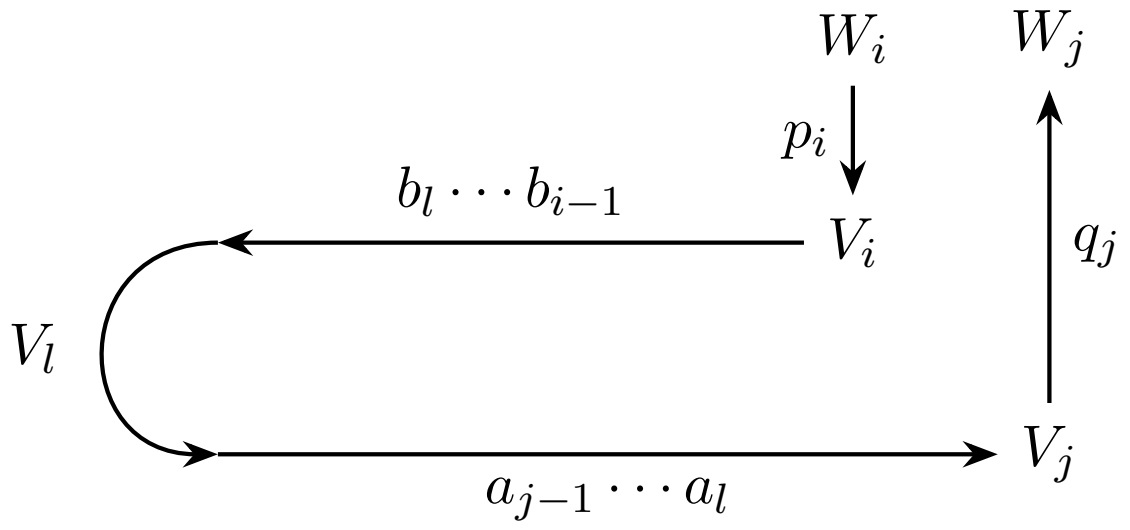
\begin{figure}[ht]
\begin{tikzpicture}[
    >=Stealth,
    thick,
    every node/.style={font=\small}
]
    \node (source) at (6,1.35) {$W_{j}$};
    \node (vsource) at (6,-1.4) {$V_{j}$};
    \node (vtarget) at (4.7,0) {$V_{i}$};
    \node (target) at (4.7,1.35) {$W_i$};

    \draw[<-] (source) --
        node[right] {$q_{j}$} (vsource);

    \draw[<-] (vsource.west) --node[below] {$a_{j-1}\cdots a_{l}$}(0.5,-1.4);

    \draw[<-](0.5,-1.4).. controls (-0.5,-1.4) and (-0.5,0) ..(0.5,0);

    \node[left] at (-0.4,-0.7) {$V_{l}$};

    \draw[<-] (0.5,0) --node[above] {$b_{l}\cdots b_{i-1}$}(vtarget.west);

    \draw[<-] (vtarget) --node[left] {$p_i$} (target);
\end{tikzpicture}
\caption{A ``boot-shaped'' path $q_{j\la l} p_{l\la i}\colon W_i\to W_j$}
\label{bootpic}
\end{figure}

\begin{remark}\label{bootremark}
    \begin{enumerate}
        \item We set the notation $p_{i\la i}=p_i,\ q_{j\la j}=q_j$.
        \item Comparing to \cite[\S 2.1]{MVComparison}, in our notation, the direction of arrow has changed from $\to$ to $\la$ to better reflect the order of composition. 
    \end{enumerate}
\end{remark}
Consider the linear map
\begin{equation}\label{bootlinearmap}
q_{j\la l} p_{l\la i}\colon  W_i\to W_j,\ 1\leq l\leq\min{i,j},
\end{equation}
which is a ``boot-shaped'' path, as depicted in \Cref{bootpic}. 

Let $\beta$ be a linear form on $\Hom(W_i,W_j)$. The function $\beta(q_{j\la l} p_{l\la i})$ is a $\GL(v)$-invariant function on $\Lambda^{-1}(0)$ (as restrictions of functions on $M(v,w)$) because it starts from and ends at the framings $W$. It turns out that all such invariant functions generate  $\C[\hM_0(v,w)]=\C[\Lambda^{-1}(0)]^{\GL(v)}$; see \Cref{bootgenerator}.


\begin{theorem}\cite[Theorem 2.2.1]{MVComparison}\label{bootgenerator}
The algebra $\C[\hM_0(v,w)]$ is generated by polynomials of the form $\beta(q_{j\la l}p_{l\la i})$, where 
$1\leq i,j\leq m,\ 1\leq l\leq\min(i,j)$, and $\beta$ is a linear form on $\Hom(W_i,W_j)$.
\end{theorem}

\subsection{Mirkovi{\'c}--Vybornov transverse slice $T_{\mu}$}\label{MVybslicereview}

We review the definition of Mirkovi{\'c}--Vybornov transverse slice $T_{\mu}$ in this section, following \cite[\S 3.2]{MVComparison} and \cite[\S 5.3]{WWYquantumMV}.

Let $e_{\mu}\in\gl_N(\C)$ be a nilpotent element corresponding to the partition $\mu=(\mu_1,\cdots,\mu_r)\vdash N$. Let $\{e_{\mu},h_{\mu},f_{\mu}\}$ be an $\sl_2$-triple. Let $L_i$ denote the $i$-dimensional irreducible $\sl_2$-representation. Decompose $\C^N$ as $\sl_2$-representations, one has $\C^N=\bigoplus_iM_i\otimes L_i$,
where $M_i$ is the multiplicity space. Then \[
\hg=\gl_N(\C)=\End(\C^N)=\bigoplus_{i,j}\Hom(M_j,M_i)\otimes L_j^*\otimes L_i.
\]
Chose the subspace $C_{\mu}$ as
\begin{equation*}
    C_{\mu}=\bigoplus_{i,j}\Hom(M_j,M_i)\otimes\ker(f_{\mu},L_i)\otimes\ker(f_{\mu}^{i},L_j^*)\subset\End(\C^N)
\end{equation*}
and define the Mirkovi{\'c}--Vybornov transverse slice, which we call \emph{transverse slice} in the rest of exposition for simplicity,
\begin{equation}\label{Tgldef}
    T_{\mu}=e_{\mu}+C_{\mu}.
\end{equation}

\begin{proposition}\cite[Lemma 3.2]{MVComparison}\label{sliceproperties}
The transverse slice $T_{\mu}$ satisfies the following properties.
\begin{enumerate}
    \item $T_{\mu}\cap\OO_{\mu}=\{e_{\mu}\}$; and $G\cdot T_\mu$ is open in $\hg$.
    \item $T_{\mu}\cap\bO_{\lambda}\neq\varnothing$ if and only if $\lambda\geq\mu$. Moreover, the intersection $T_{\mu}\
     \pitchfork\ \OO_{\lambda}$ is transversal provided it is nonempty.
\end{enumerate}
\end{proposition}



For the partition $\mu=(\mu_1,\mu_2,\cdots,\mu_r)$, let $\mu^t=(\mu^t_1,\mu^t_2,\cdots,\mu^t_m)$ denote the transpose of $\mu$, where
\begin{equation}\label{mutranspose}
    \mu^t_i:=\#\{j\mid \mu_j\geq i\},
\end{equation}
We define a tuple $w=(w_1,w_2,\ldots,w_m)$ as
\begin{equation}\label{widef}
 w_i:=\mu_i^t-\mu^t_{i+1}=\#\{j\mid \mu_j=i\},    
\end{equation}

We assume the nilpotent element $e_{\mu}$ has upper triangular Jordan blocks. Then the transverse slice $T_{\mu}$ has the following matrix representative \eqref{Tslicerepblock}, as a slight variation of the presentation in \cite[\S 5.3]{WWYquantumMV}. 
\begin{equation}\label{Tslicerepblock}
T_{\mu}
=
\left\{
Y=(Y_{ij})\in\mathfrak{gl}_N :
\begin{aligned}
&(a)\quad Y_{ij}\text{ is a }i\times j\text{ block matrix} \\&\quad\text{with each block of size }w_i\times w_j. \\
&(b)\quad Y_{ii}\text{ has }\id_{w_i}\text{on the superdiagonal, and arbitrary } \\ &\quad \text{blocks in the final row block; zero blocks elsewhere.}\\
&(c)\quad Y_{ij}\text{ for }i\neq j\text{ has arbitrary blocks in the final row,}\\
&\quad\text{up to the}\min(i,j)\text{-th column; zero blocks elsewhere.}
\end{aligned}
\right\}
\end{equation}

The block matrix $Y_{ij}$ has interesting entries only in its final block row, we have
\begin{equation}\label{Yijbasis}
Y_{ij}=
\begin{pmatrix}
0 & \delta_{ij}\id_{w_i} & 0 & 0 & 0 & \cdots & 0\\
0 & 0 & \delta_{ij}\id_{w_i} & 0 & \ddots & \ddots & \vdots\\
\vdots & \vdots & \ddots & \ddots & \ddots & \ddots & 0\\
0 & 0 & & \ddots & \ddots & 0 & 0\\
\vdots & \ddots & \ddots & & \ddots & \delta_{ij}\id_{w_i} & 0\\
0 & \cdots & 0 & 0 & \cdots & 0 & \delta_{ij}\id_{w_i}\\
\alpha_{ij}^{(1)} & \cdots & \alpha_{ij}^{(\min(i,j))} & 0 & \cdots & 0 & 0
\end{pmatrix},
\end{equation}
where $\delta_{ij}$ is the Kronecker delta, and $\alpha_{ij}^{(h)}\in\Hom(W_j,W_i)\simeq \Mat_{w_i\times w_j}(\C)$.

\subsection{The Mirkovi{\'c}--Vybornov isomorphism}

By \Cref{sliceproperties}, we have $T_{\mu}\cap\bO_{\lambda}\neq\varnothing$ if and only if $\lambda\geq\mu$. For a pair of partitions $\lambda=(\lambda_1,\cdots,\lambda_s)\geq\mu=(\mu_1,\cdots,\mu_r)$, we define the \emph{nilpotent transverse slice}
\begin{equation}\label{nilptransversedef}
    T_{\lambda,\mu}:=T_{\mu}\cap\bO_{\lambda}.
\end{equation}


Set $m:=\lambda_1$, and extend $\mu^{t}$ by zeros to length $m$. Then $\lambda^t$ and $\mu^t$ both have $m$ rows. We have defined a tuple $w=(w_1,\cdots,w_m)$ from $\mu$ in \eqref{widef}. Following \cite[(11)]{MVComparison}, we define another tuple $v=(v_1,v_2,\ldots,v_m)$ as
\begin{equation*}
    v_i:=
    \sum_{j=i+1}^{m} \lambda^t_j
    -
    \sum_{j=i+1}^{m}(j-i)w_j.
\end{equation*}
Together with the definition of the transpose in \eqref{mutranspose}, it is easy to verify that
\begin{equation}\label{videf}
    v_i=
    \sum_{j=1}^{i}(\mu^t_j-\lambda^t_j).
\end{equation}

Following \cite[\S 7.1]{MVComparison}, we introduce the enlarged framing space 
\begin{equation}\label{enlargedW}
    \widetilde{W}=\bigoplus_{1\leq j'\leq j\leq m}W_j^{(j')}.
\end{equation}
where $W_j^{(j')}$ is a copy of $W_j$. We can compute
\begin{equation*}
    \dim\widetilde W=\sum_{j=1}^m j\dim W_j=\sum_{j=1}^m jw_j=\sum_{j=1}^m j(\mu^t_j-\mu^t_{j+1})=\sum_{j=1}^m\mu^t_j=N.
\end{equation*}
Therefore, we have an identification $\End(\widetilde W)\simeq \gl_N(\C)=\hg$. Recall the slice $T_{\mu}\subset \hg$ defined in \eqref{Tgldef} and its matrix representation \eqref{Tslicerepblock}. Following \cite[Lemma 7.2, eq~(45)]{MVComparison}, we define the following morphism
\begin{equation}\label{phidef}
      \begin{aligned}
        \Phi_{v,w}\colon \Lambda^{-1}(0)&\to T_{\mu}  \\
        (a,b,p,q)&\mapsto X=\Phi_{v,w}(a,b,p,q),
        \end{aligned}
\end{equation}
where $X=(X_{ij})_{1\leq i,j\leq m}$ is given blockwise as follows. For $1\leq i,j\leq m$, $1\leq i'\leq i$, and $1\leq j'\leq j$, we set
\begin{equation}\label{Xijdef}
  (X_{ij})_{i'j'}=\begin{cases}
        \id_{W_i},\ &\text{if } j'=i'+1,\ i=j, \\
        q_{i\la j'}p_{j'\la j},\  &\text{if } i'=i,\ 1\leq j'\leq\min(i,j), \\
        0,\ &\text{otherwise},  
    \end{cases}
\end{equation}
where $q_{i\la j'}p_{j'\la j}\colon W_j\to W_i$ is the boot-shaped path defined in \eqref{bootlinearmap}. With \eqref{Yijbasis}, one can see that \eqref{phidef} is well defined. Moreover, it is easy to observe that the morphism $\Phi_{v,w}$ in \eqref{phidef} is $\GL(v)$-invariant because linear forms on the boot-shaped paths are invariant; hence, it descends to the quotient $\hM_0(v,w)=\Lambda^{-1}(0)\gitquo\GL(v)$, which we denote as 
\begin{equation}\label{m0T}
    \phi_{v,w}\colon \hM_0(v,w)\to T_{\mu}.
\end{equation}
From \Cref{bootgenerator}, we see that \eqref{m0T} is a closed embedding because the generators of $\C[\hM_0(v,w)]$ all show up in the entries of $X=\Phi_{v,w}(a,b,p,q)$ by the definition \eqref{Xijdef}. In fact, \eqref{m0T} is an isomorphism onto the image $T_{\lambda,\mu}\subset T_{\mu}$, according to the following \Cref{MVisothm}.


\begin{theorem}\cite[Theorem 5.2 and eq.~(45)]{MVComparison}\label{MVisothm}
Fix partitions $\lambda\geq\mu$ of $N$ with $\lambda_1=m$. Define $w=(w_1,\ldots,w_{m})$ as $w_i:=\mu_i^t-\mu^t_{i+1}=\#\{j\mid \mu_j=i\}$, and $v=(v_1,\cdots,v_m)$ with $v_i=\sum_{j=1}^{i}(\mu^t_j-\lambda^t_j)$. There is an isomorphism
    \begin{equation}\label{phiiso}
        \begin{aligned}
        \phi_{v,w}\colon \hM_0(v,w)&\xrightarrow[]{\sim} T_{\lambda,\mu}  \\
        [a,b,p,q]&\mapsto X,
        \end{aligned}
    \end{equation}
where $X$ is defined in \eqref{Xijdef}.
\end{theorem}

\begin{proof}

Recall $\hM_1(v,w)$ defined in \eqref{m1def}. By \cite[Theorem 5.2]{MVComparison}, we have
\begin{equation*}
    \begin{aligned}
    \phi_{v,w}|_{\hM_1(v,w)}\colon \hM_1(v,w) \xrightarrow[]{\sim} T_{\lambda,\mu}
    \end{aligned}
\end{equation*}
is an isomorphism.

We compute that
\begin{equation*}
    \begin{aligned}
        &v_{i+1}+v_{i-1}+w_i-2v_i\\
        =&\sum_{j=1}^{i+1}(\mu^t_j-\lambda^t_j)+\sum_{j=1}^{i-1}(\mu^t_j-\lambda^t_j)+\mu_i^t-\mu^t_{i+1}-2\sum_{j=1}^{i}(\mu^t_j-\lambda^t_j)\\
        =&(\mu^t_{i+1}-\lambda^t_{i+1})+\mu_i^t-\mu^t_{i+1}-(\mu^t_{i}-\lambda^t_{i})\\
        =&\lambda_i^t-\lambda^t_{i+1}\geq 0.
    \end{aligned}
\end{equation*}
By \Cref{m1m0compare}, we have $\hM_1(v,w)=\hM_0(v,w)$. Hence, we obtain 
\begin{equation*}
    \begin{aligned}
    \phi_{v,w}\colon \hM_0(v,w) \xrightarrow[]{\sim} T_{\lambda,\mu}
    \end{aligned}
\end{equation*}
\end{proof}

By abuse of notation, the closed embedding \eqref{m0T} and the isomorphism \eqref{phiiso} are both denoted as $\phi_{v,w}$. We also write $\Phi$ for $\Phi_{v,w}$ and $\phi$ for $\phi_{v,w}$ when there is no confusion.

\section{A combinatorial classification of $4$-dimensional nilpotent transverse slices}\label{codim4combinatorial}

\subsection{Minimal singularities in type A}
We follow \cite{KPminimalGLn} in this section. Let $\lambda,\mu \vdash N$ be partitions and $\OO_{\lambda},\OO_{\mu}$ be the corresponding nilpotent orbits as before.

\begin{definition}
    We say that $\lambda>\mu$ is a \emph{minimal degeneration} if there is no partition $\nu$ such that
    \[
    \lambda>\nu>\mu.
    \]
\end{definition}

\begin{proposition}\cite[Proposition 1.3 b)]{KPminimalGLn}\label{dimprop} 
Let $\lambda$ be a partition and $\lambda^t$ denote the transpose. We have
\[
\dim\OO_{\lambda}=2\sum_{i<j}\lambda^t_i\lambda^t_j.
\]
\end{proposition}

Let $\hg=\gl_{N}(\C)$ and let $\N\subset\hg$ denote the nilpotent cone. We have 
\[
\N=\bO_{\reg}=\bO_{(N)},\qquad\OO_{\text{subreg}}=\OO_{(N-1,1)},\qquad \OO_{\min}=\OO_{(2,1^{N-2})}
\]

Brieskorn identified the singularity of the intersection of a subregular Slodowy slice with the nilpotent cone with a Kleinian singularity of type $A_{N-1}$; see \cite{slodowy1980simple}. We recall its realization as a quiver variety.

\begin{proposition}\label[proposition]{Kleinianlemma}
    Let $\lambda=(N)>\mu=(N-1,1)$ be the degeneration from the regular to the subregular nilpotent orbit.
    The transverse slice
    \[
        T_{\lambda,\mu}=T_{\text{subreg}}\cap\N
        \simeq \Spec\C[x,y,z]/(xy-z^N)
    \]
    is the Kleinian singularity of type $A_{N-1}$.
\end{proposition}
\begin{proof}
      Under the Mirkovi\'c--Vybornov isomorphism
    $T_{\lambda,\mu}\simeq\hM_0(v,w)$ in \Cref{MVisothm}, the dimension and framing vectors are given by
    \[
    v_i=1,\ w_i=\delta_{i,1}+\delta_{i,N-1},
        \ 1\leq i\leq N-1.
    \]
    Kronheimer realized the Kleinian singularity of type $A_{N-1}$ using the extended Dynkin quiver \cite{Kronheimer}. For an explicit isomorphism using the finite Dynkin quiver, see \cite[Example 6.2]{Nakajima25}.
    
\end{proof}

Define
\begin{equation}
    a_{N-1}:=\overline{\OO_{\min}}(\sl_N),
\end{equation}
which admits a symplectic resolution $T^*\pr^{N-1}\to\overline{\OO_{\min}}(\sl_N)$; see \cite[\S 2.4]{KPminimalGLn}.

Let $S_\mu$ denote the Slodowy slice to $e_\mu\in\OO_\mu$. According to \cite[Lemma 4.1]{KPminimalGLn},
the singularities
\[
    \Sing(e_\mu,\bO_\lambda)=\Sing(e_\mu,S_\mu\cap\bO_\lambda)
\]
are smoothly equivalent. For the definition of smooth equivalence, see \cite[Definition 2.1]{KPminimalGLn}. The slice $T_\mu$ has the same transversality property as $S_\mu$, by \Cref{sliceproperties}, which is the main property being used in the proof of \cite[Lemma 4.1]{KPminimalGLn}. Hence, we also have 
\begin{equation*}
    \Sing(e_\mu,\bO_\lambda)=\Sing(e_\mu,T_\mu\cap\bO_\lambda).
\end{equation*}
We denote their common singularity type by $\Sing(\OO_\mu,\bO_\lambda)$. Moreover Kraft and Procesi also showed that
\begin{equation}\label{slicesmoothequivalence}
  \Sing(\OO_\mu,\bO_\lambda)=\Sing(\OO_{\mu'},\bO_{\lambda'})  
\end{equation}
are smoothly equivalent if $(\lambda',\mu')$ is obtained from $(\lambda,\mu)$ by removing common initial rows and columns \cite[Proposition 3.1]{KPminimalGLn}. Using simultaneous row and column removal, Kraft and Procesi classified the singularities arising from minimal degenerations as follows.

\begin{proposition}\cite[Corollary 1.4, Theorem 3.2]{KPminimalGLn}\label{mindegenerationprop}
    Let $\lambda>\mu$ be a minimal degeneration, then we have the following two cases.
\begin{enumerate}[label=\Roman*)]
    \item $\codim_{\C}(\OO_{\mu},\bO_{\lambda})=2$ and $\mu$ is obtained from $\lambda$ by moving one box down to the next row. If the box is moved from the $i$-th row to the $(i+1)$-th row, set $r=\lambda_i-\lambda_{i+1}-1$. We have $\Sing(\OO_{\mu},\bO_{\lambda})=A_r$. 
    \item $\codim_{\C}(\OO_{\mu},\bO_{\lambda})=2r$  and $\mu$ is obtained from $\lambda$ by moving one box down to the adjacent column on its left; if the box is moved from the $i$-th row to the $j$-th row then $r=j-i$. We have $\Sing(\OO_{\mu},\bO_{\lambda})=a_r$.

\end{enumerate}
\end{proposition}

Using Maffei's construction \cite{Maffei}, Henderson strengthened the smooth equivalence of row and column removal \Cref{slicesmoothequivalence} to a base-point-preserving isomorphism \cite[Corollary 9.3]{Henderson}
\[
(e_{\mu},S_{\mu}\cap\bO_{\lambda})\simeq (e_{\mu'},S_{\mu'}\cap\bO_{\lambda'}).
\]

Using the Mirkovi\'c--Vybornov isomorphism, we
establish analogous results for the transverse
slices $T_{\lambda,\mu}=T_{\mu}\cap\bO_{\lambda}$ in \Cref{rowremoval,columnremoval}.



\subsection{Row and column removal}
The following is a generalization of the removal of common initial rows of \cite[Proposition 7.3.1]{Li19} and \cite[\S 9]{Henderson}.

\begin{proposition}[Generalized row removal]\label[proposition]{rowremoval}
Let $\lambda>\mu$ be partitions of $N$. Suppose that $\lambda_k=\mu_k=L$ and $\sum_{j<k}\lambda_j=\sum_{j<k}\mu_j$. Let $\dlambda,\dmu$ be obtained by removing the $k$-th row from both partitions. Then there is an isomorphism $T_{\lambda,\mu}\simeq T_{\dlambda,\dmu}$.
\end{proposition}
\begin{proof}

Recall the definition of the dimension vector \eqref{videf}, we have
\[
v_i=\sum_{j=1}^i(\mu_j^t-\lambda_j^t)=\dv_i,\ \forall i,
\]
because removing a common row does not affect the difference of their transposes. Recall the definition of the framing vector \eqref{widef},
\[
\dw_i=\#\{j\mid \dmu_j=i\}=w_i-\delta_{i,L},\ \forall i.
\]
Since $\sum_{j<k}\lambda_j=\sum_{j<k}\mu_j$ and $\lambda_k=\mu_k=L$, we have that $\sum_{j>k}\lambda_j=\sum_{j>k}\mu_j$. It follows that
\[
v_L=\sum_{j=1}^L(\mu_j^t-\lambda_j^t)=\sum_{1\leq j\leq k}(L-L)+\sum_{j>k}(\lambda_j-\mu_j) =0+0=0.
\]
Since $v_L=\dv_L=0$, changing the framing dimension at the vertex $L$ does not change the quiver variety. We have the following $\GL(v)$-equivariant linear isomorphism between vector spaces
\begin{equation}\label{quiverrowmap}
    \begin{aligned}
      \Psi_{\row}\colon M(\dv,\dw)&\xrightarrow[]{\sim} M(v,w) \\
      (a,b,p,q) &\mapsto (a,b,p,q).
    \end{aligned}
    \end{equation}
This isomorphism preserves the moment-map equations in \eqref{momentmap1}, so it induces the isomorphism
\[
\psi_{\row}\colon\hM_0(\dv,\dw)\xrightarrow[]{\sim} \hM_0(v,w)
\] 
By \Cref{MVisothm}, there are isomorphisms
\begin{equation}\label{quiverrowidentify}
    \varphi_{v,w}\colon \hM_0(\dv,\dw)\to T_{\dlambda,\dmu},\qquad \varphi_{\dv,\dw}\colon \hM_0(v,w)\to T_{\lambda,\mu},
\end{equation} 
Hence, we obtain  $T_{\lambda,\mu}\simeq   T_{\dlambda,\dmu}$.
\end{proof}

The vanishing $v_L=0$ in the proof of \Cref{rowremoval} is the same mechanism underlying the horizontal-cut discussed in
\cite[discussion after Corollary 9.4]{Henderson}. The following is the same as the removal of common ``initial columns'' of \cite[Propositions 7.3.1]{Li19} and \cite[Corollary 9.3]{Henderson}.

\begin{proposition}[Column removal]\label[proposition]{columnremoval}
Let $\lambda>\mu$ be partitions of $N$. Suppose that $\lambda_1^{t}=\mu_1^{t}$, i.e. their initial column agree. Let $\clambda,\cmu$ be obtained by removing the first column from both partitions. There is an isomorphism $T_{\lambda,\mu}\simeq   T_{\clambda,\cmu}$

\end{proposition}
\begin{proof}
    The proof is similar to that of \Cref{rowremoval}. By \eqref{videf} and \eqref{widef}, we have that 
    \[
    v_1=0;\ \cv_i=v_{i+1},\ \cw_i=w_{i+1},\ \forall i.
    \]
    Deleting the zero-dimensional first vertex $v_1$ and reindexing the remaining vertices leaves the quiver variety unchanged, thus we have the linear isomorphism between vector spaces
     \begin{equation}\label{quivercolumnmap}
    \begin{aligned}
      \Psi_{\col}\colon M(\cv,\cw)&\xrightarrow[]{\sim} M(v,w) \\
      (\check a,\check b,\check p,\check q)_i &\mapsto (a,b,p,q)_i=\begin{cases} 
        0, & i=1\\
        (\check a_{i-1},\check b_{i-1},\check p_{i-1},\check q_{i-1}), &i>1.
      \end{cases}     
    \end{aligned}
    \end{equation}
    We have $\GL(v_1)=\{1\}$, hence $\GL(v)\simeq \GL(\cv)$. Thus isomorphism $\Psi_{\col}$ is $\GL(v)$-equivariant and it preserves the zero-fiber of the moment map. Therefore, \eqref{quivercolumnmap} induces the isomorphism \begin{equation}
        \psi_{\col}\colon \hM_0(\cv,\cw)\xrightarrow[]{\sim} \hM_0(v,w).
    \end{equation}
    Recall from \Cref{MVisothm}, there are isomorphisms
    \[
    \phi_{\cv,\cw}\colon \hM_0(\cv,\cw)\xrightarrow[]{\sim} T_{\clambda,\cmu},\qquad \phi_{v,w}\colon \hM_0(v,w)\xrightarrow[]{\sim} T_{\lambda,\mu}.
    \]
    Hence, we obtain $T_{\lambda,\mu}\simeq   T_{\clambda,\cmu}$.
\end{proof}

\subsection{Codimension-$4$ degenerations}

By \Cref{rowremoval,columnremoval}, to classify $T_{\lambda,\mu}$, it suffices to consider pairs $(\lambda,\mu)$ for which no further simultaneous row or column removal are possible.

\begin{proposition}\label[proposition]{codim4threecases}
A pair $\lambda>\mu$ with $\dim T_{\lambda,\mu}=4$, after simultaneous row and column removal of \Cref{rowremoval,columnremoval}, falls into one of the following cases.
    \begin{enumerate}
      \item\label{codim4case1}
         $(n)>(n-2,2),\ n\ge4$.
      \item\label{codim4case2}
          $(m,n)>(m-1,n,1),\ m>n\ge1$.
      \item\label{codim4case3}
       $(m,n,k)>(m-1,n+1,k-1,1),\ m-2\geq n\geq k\geq 2$. Moreover, in this case, one has $T_{\lambda,\mu}\simeq \tA_{k-1}\times \tA_{m-n-1}$, a product of Kleinian singularities.
    \end{enumerate}
\end{proposition}
\begin{proof}
Nilpotent orbits are even dimensional by \Cref{dimprop}. A codimension-$4$ degeneration is therefore either minimal or a composition of two minimal degenerations of codimension $2$ as in \Cref{mindegenerationprop}. Thus, we have the following three possibilities.
    \begin{enumerate}
        \item $\mu$ is obtained from $\lambda$ by moving two boxes down to the next row.
        \item $\mu$ is obtained from $\lambda$ by moving one box down two rows. This includes the minimal degeneration $a_2$ obtained by moving one box down two rows to the adjacent column.
        \item $\mu$ is obtained from $\lambda$ by moving two boxes from two nonadjacent rows, each to the next row.
    \end{enumerate}
    More formally, we have
    \begin{enumerate}
        \item There exists $i\in\Z_{>0}$ such that $\lambda_j=\mu_j$ for $j\neq i,i+1$ and $\mu_i=\lambda_i-2\geq\mu_{i+1}=\lambda_{i+1}+2$. Removing common initial rows and columns as in \Cref{rowremoval,columnremoval}, we obtain the degeneration $(n)>(n-2,2)$.
        \item There exists $i\in\Z_{>0}$ such that $\lambda_j=\mu_j$ for $j\neq i,i+2$ and $\mu_i=\lambda_i-1\geq\mu_{i+1}=\lambda_{i+1}\geq\mu_{i+2}=\lambda_{i+2}+1$. Removing common initial rows and columns as in \Cref{rowremoval,columnremoval}, we obtain the degeneration $(m,n)>(m-1,n,1)$.
        \item There exists $i,j\in\Z_{>0}$ with $|i-j|>1$ such that $\lambda_s=\mu_s$ for $s\neq i,i+1,j,j+1$ and $\mu_i=\lambda_i-1\geq\mu_{i+1}=\lambda_{i+1}+1,\ \mu_j=\lambda_j-1\geq\mu_{j+1}=\lambda_{j+1}+1$. Removing common initial rows and columns as well as potential middle or last rows as in \Cref{rowremoval,columnremoval}, we obtain the degeneration $(m,n,k)>(m-1,n+1,k-1,1)$.
    \end{enumerate}

Lastly, we show that in the third case (\ref{codim4case3}), where $\lambda=(m,n,k)>\mu=(m-1,n+1,k-1,1)$, we have $T_{\lambda,\mu}=\tA_{k-1}\times \tA_{m-n-1}$. By \Cref{MVisothm}, we have the isomorphism 
\[
\phi_{v,w}\colon\hM_0(v,w)\to T_{\lambda,\mu},
\]
where
\[
v_i=
\begin{cases}
1,&1\le i\le k-1\ \text{or}\ n+1\le i\le m-1,\\
0,& k\leq i\leq n,
\end{cases}
\]
and 
\[
w_i=\delta_{i,1}+\delta_{i,k-1}+\delta_{i,n+1}+\delta_{i,m-1}.
\]
It is clear that
\[
\hM_0(v,w)=\hM_0(v',w')\times \hM_0(v'',w''),
\]
where $v'=(v_1,\cdots,v_{k-1}),\ w'=(w_1,\cdots,w_{k-1});v''=(v_{n+1},\cdots,v_{m-1}),\ w''=(w_{n+1},\cdots,w_{m-1})$.
By \Cref{Kleinianlemma}, we have that $\hM_0(v',w')$ (resp.$\hM_0(v'',w'')$) is a Kleinian singularity of types $\tA_{k-1}$ (resp. $\tA_{m-n-1}$).    
\end{proof}

\begin{figure}[ht]
\centering
\scalebox{0.8}{\begin{tikzpicture}
    \node at (0.2,0) (43) {\ydiagram{4,2}}; 
    \node at (-2.5,0) () {\scalebox{1.2}{$\lambda=(4,2)$}}; 
    \node at (-3,-2.8) (33) {\ydiagram{3,3}}; 
    \node at (3,-2.8) (421) {\ydiagram{4,1,1}}; 
    \node at (-5.5,-2.8) () {\scalebox{1.2}{$\nu=(3,3)$}}; 
    \node at (0,-6) (321) {\ydiagram{3,2,1}};
    \node at (5.5,-2.8) () {\scalebox{1.2}{$\nu'=(4,1,1)$}}; 
    \node at (-2.5,-6) () {\scalebox{1.2}{$\mu=(3,2,1)$}}; 
    \draw (0.5,-0.8) -- (3,-1.7);
    \node at (-2.2,-1.2) () {\scalebox{1.2}{$\tA_1$}};
    \draw (-0.5,-0.8) -- (-3,-2);
    \node at (2.4,-1.15) () {\scalebox{1.2}{$\tA_1$}};
    \draw (-3,-3.5) -- (-0.5,-4.8);
    \node at (-1.9,-4.5) () {\scalebox{1.2}{$\tA_2$}};
    \draw (3,-3.8) -- (0.5,-4.8);
    \node at (2.1,-4.55) () {\scalebox{1.2}{$\tA_2$}};
\end{tikzpicture}}
\caption{Hasse diagram for the degeneration $\lambda=(4,2)>\mu=(3,2,1)$}
\label{42-321degeneration}
\end{figure}
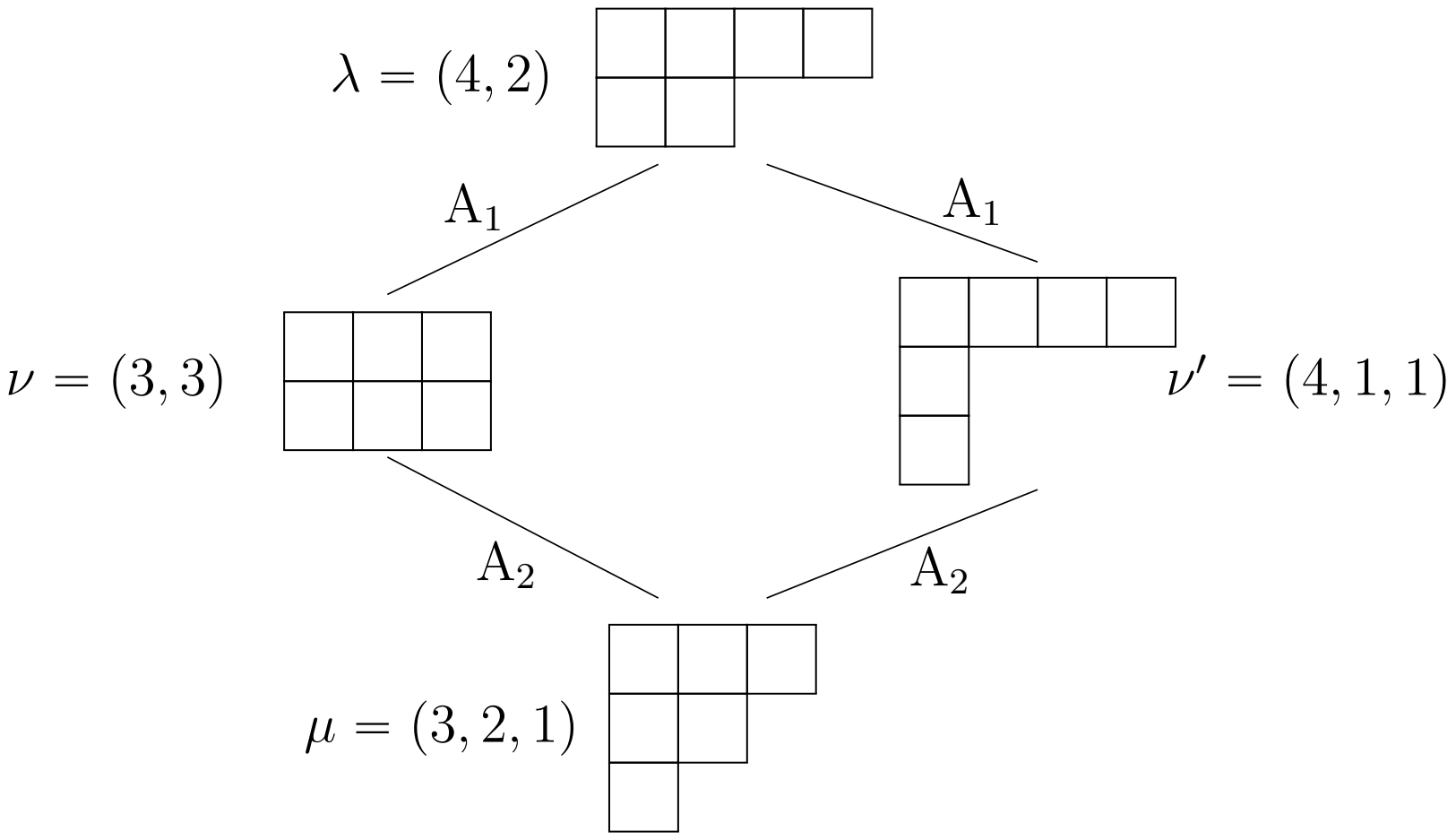

In \Cref{42-321degeneration}, we depict the Hasse diagram of a codimension-$4$ degeneration $\lambda=(4,2)>\mu=(3,2,1)$ in case (\ref{codim4case2}), where one can see that intermediate orbits $\nu,\nu'$ occur. 

\section{Signed row and column removal}\label{signed}

Recall that $\hg=\gl_N(\C)$ and $G=\GL_N(\C)$. Consider the Lie algebra involution $\sigma=\Ad(\diag\{I_p,-I_q\})$ with $p+q=N$. We can decompose $\hg=\hk\oplus\hp$, where $\hk=\hg^{\sigma}=\gl_p(\C)\oplus\gl_q(\C)$. We have $ K=\GL_p(\C)\times\GL_q(\C)$.

\subsection{Signed Young diagrams and nilpotent $K$-orbits in $\hp$}\label{signedYoungreview}
We follow \cite[\S 9]{CMnilp} to review signed Young diagrams.

\begin{definition}\label[definition]{signedYoungdef}
    A \emph{signed Young diagram} is a Young diagram in which every box is labeled with a $+$ or $-$ sign in such a way that signs alternate across rows (they need not alternate down columns).
\end{definition}
Two signed diagrams are regarded as equivalent if and only if one can be obtained from the other by interchanging rows of equal length. The \emph{signature} of a signed diagram is the ordered pair $(p,q)$ with $p+q=N$, where $p$ is the number of boxes labeled $+$ and $q$ is the number of boxes labeled $-$.

\begin{theorem}\cite[Theorems 9.3.3, 9.5.1]{CMnilp}
    Nilpotent $K$-orbits in $\hp$ are parametrized by signed Young diagrams of signature $(p,q)$.
\end{theorem}

For a fixed partition $\mu$, the $K$-orbits in $\OO_{\mu}\cap\hp$ are parametrized by signed Young diagrams of shape $\mu$ with signature $(p,q)$.

\begin{example}
    Consider $\hg=\gl_6(\C)$ with the Lie algebra involution $\sigma=\Ad(\diag\{I_3,-I_3\})$. For $\mu=(3,2,1)$, there are four $K$-orbits in  $\OO_{\mu}\cap\hp$.
    \[
    \begin{ytableau}
+ & - & + \\
+ & - \\
-
\end{ytableau}\qquad \begin{ytableau}
+ & - & + \\
- & + \\
-
\end{ytableau}\qquad \begin{ytableau}
- & + & - \\
+ & - \\
+
\end{ytableau}\qquad \begin{ytableau}
- & + & - \\
- & + \\
+
\end{ytableau}
    \]
\end{example}

\subsection{Signed row and column removal}\label{signedremovalsubsection}

Let $\mu=(\mu_1,\cdots,\mu_r)$ be a Young diagram. Let $\varepsilon=(\varepsilon_1,\cdots,\varepsilon_r)$ be an array of signs, i.e. $\varepsilon_i\in\{1,-1\}$, identified with the signs $+$ and $-$. We write $\bmu=(\mu,\varepsilon)$ for the signed Young diagram of shape $\mu$ whose signs in the first column are given by $\varepsilon$. The signs of the remaining boxes are determined by the definition of the signed Young diagram as signs alternate across rows, cf. \Cref{signedYoungdef}.


Recall $\widetilde{W}\simeq \C^N$ defined in \eqref{enlargedW}. Let $e_{\mu}\in\End(\widetilde{W})$ denote the nilpotent matrix of standard Jordan normal form associated with the partition $\mu$. Choose a Jordan basis $\{E_i^j\mid 1\le i\le r,\ 1\le j\le\mu_i\}$, such that $E_i^j$ corresponds to the box in the $i$-th row and $j$-th column of the Young diagram $\mu$. We have
\[
e_\mu E_i^{j+1}=E_i^j.
\]

Let $\bmu$ be a signed Young diagram of signature $(p,q)$. we can recover a Lie algebra involution $\sigma$ such that $e_{\mu}\in\OO_{\mu}\cap\hp$. Let $\widetilde W_+$ (resp. $\widetilde W_-$) be the span of the Jordan basis vectors corresponding to boxes labeled $+$ (resp. $-$). Decompose 
\[
\widetilde W=\widetilde W_+\oplus \widetilde W_-.
\]
We define $D\colon \widetilde{W}\to \widetilde{W}$ as
\begin{equation}\label{Ddef}
    D|_{\widetilde{W}_+}=1,\quad D|_{\widetilde{W}_-}=-1.
\end{equation}
The matrix $D$ is conjugate to $\diag\{I_p,-I_q\}$.
Moreover, set
\begin{equation}\label{sigmadef}
\sigma:=\Ad(D): \End(\widetilde{W})\to\End(\widetilde{W}) ,\quad \theta:=-\sigma.
\end{equation}
We then have
\[
D E_i^j=(-1)^{j-1}\varepsilon_i E_i^j.
\]
Consequently,
\begin{equation}\label{sigmathetadef}
    \sigma(e_{\mu})=De_\mu D^{-1}=-e_\mu, \ \theta(e_\mu)=e_\mu.
\end{equation}
Note that, with respect to the chosen Jordan basis, the involution $\theta$ is determined by the sign sequence $\varepsilon$ of $\bmu$. When we wish to emphasize this dependence, we write $\theta_\varepsilon$ instead of $\theta$. 

\begin{definition}
Let $\lambda\geq\mu$ be partitions of $N$. We say that $(\lambda,\mu,\theta)$ is a \textit{compatible triple} if there exists a signed Young diagram $\bmu=(\mu,\varepsilon)$ such that $\theta$ is the anti-Poisson involution associated with $\bmu$ as in \eqref{sigmadef}.
\end{definition}


For a compatible triple $(\lambda,\mu,\theta)$, the transverse slice $T_{\mu}=e_{\mu}+C_{\mu}$, defined in \eqref{Tgldef}, is preserved by $\theta$. Recall that $\theta=-\Ad(D)$ as in \eqref{sigmadef}, so it preserves the nilpotent Jordan type of $\lambda$, hence the orbit closure $\bO_{\lambda}$. Therefore, $\theta$ restricts to the nilpotent transverse slice $T_{\lambda,\mu}=T_{\mu}\cap\bO_{\lambda}$. It makes sense to speak about the scheme-theoretic fixed-point locus $T_{\lambda,\mu}^{\theta}$. 

For a partition $\mu=(\mu_1,\cdots,\mu_r)$, we denote its transpose $\mu^t=(\mu_1^t,\cdots,\mu_m^t)$. For a signed Young diagram $\bmu=(\mu,\varepsilon)$, we define its \emph{signed row removal} of the $k$-th row $\ddot\bmu=(\dmu,\ddot\varepsilon)$ by  
\[
\dmu=(\mu_1,\cdots,\mu_{k-1},\mu_{k+1},\cdots,\mu_r),\ \ddot\varepsilon=(\varepsilon_1,\cdots,\varepsilon_{k-1},\varepsilon_{k+1},\cdots,\varepsilon_r).
\]
It is clear that $\ddot\bmu$ is still a signed Young diagram and the signs on the remaining boxes are preserved. We define the \emph{signed column removal} of the first column $\check\bmu=(\cmu,\check\varepsilon)$ with
\[
\cmu=(\mu_1-1,\ldots,\mu_{\mu_2^t}-1),\ \cvarepsilon=-(\varepsilon_1,\cdots,\varepsilon_{\mu_2^t}).
\]
It is clear that $\check\bmu$ is still a signed Young diagram and the signs on the remaining boxes are preserved.

\begin{definition}[Signed row removal]\label[definition]{simsigrow}
Let $(\lambda,\mu,\theta_{\varepsilon})$ and $(\dlambda,\dmu,\theta_{\depsilon})$ be compatible triples. We say that $(\dlambda,\dmu,\theta_{\dvarepsilon})$ is obtained from $(\lambda,\mu,\theta_{\varepsilon})$ through \emph{signed row removal} if $(\dlambda,\dmu)$ is obtained from $(\lambda,\mu)$ by removing a common row satisfying the hypothesis of \Cref{rowremoval} and $(\dmu,\dvarepsilon)$ is obtained from $(\mu,\varepsilon)$ through signed row removal.
\end{definition}

\begin{definition}[Signed column removal]\label[definition]{simsigcol}
Let $(\lambda,\mu,\theta_{\varepsilon})$ and $(\clambda,\cmu,\theta_{\cvarepsilon})$ be two compatible triples. We say that $(\clambda,\cmu,\theta_{\cvarepsilon})$ is obtained from $(\lambda,\mu,\theta_{\varepsilon})$ through \emph{signed column removal} if $(\clambda,\cmu)$ is obtained from $(\lambda,\mu)$ by removing the common initial column as in \Cref{columnremoval} and $(\cmu,\cvarepsilon)$ is obtained from $(\mu,\varepsilon)$ through signed column removal.
\end{definition}


Let $\bmu'$ be the signed Young diagram obtained from $\bmu$ through either signed row or column removal, i.e. $\bmu'=\ddot\bmu$ or $\check\bmu$. Let $\widetilde{W}'\subset \widetilde{W}$ be the subspace spanned by the basis vectors corresponding to the remaining boxes. Recall $D$ defined in \eqref{Ddef}. The subspace $\widetilde{W}'$ is $D$-stable. Set
\begin{equation}\label{theta'def}
    D':=D|_{\widetilde W'},\ \sigma'=\Ad(D'),\ \theta'=-\sigma'.
\end{equation}

Let
\begin{equation}\label{iotarhodef}
\iota:\widetilde{W}'\hookrightarrow \widetilde{W},
\qquad
\rho:\widetilde{W}\twoheadrightarrow \widetilde{W}' 
\end{equation}
be the inclusion and the projection maps. Then we have
\begin{equation}\label{Diotarho} 
D\iota=\iota D',
\qquad \rho D=D'\rho
\end{equation}
Let $e_{\mu'}\in\End(\widetilde W')$ denote the nilpotent matrix of standard Jordan form associated with the partition $\mu'$. We have $\theta'(e_{\mu'})=e_{\mu'}$ and
\[
e_{\mu'}=\rho e_\mu\iota\in\End(\widetilde{W}').
\]
Recall the slice $T_{\mu}=e_{\mu}+C_{\mu}$ defined in \eqref{Tgldef}. From the block-wise matrix representation of $T_{\mu}$ given in \eqref{Tslicerepblock}, we observe that $\iota A'\rho\in C_\mu$ for $A'\in C_{\mu'}$. Therefore, we have the following well-defined affine transformation
\begin{equation}\label{varphi}
   \begin{aligned}
      \varphi\colon T_{\mu'}&\to T_{\mu} \\
      Y'&\mapsto e_{\mu}+\iota(Y'-e_{\mu'})\rho,
   \end{aligned} 
\end{equation}
The following simple lemma will be useful in the proof of \Cref{signediso}.

\begin{lemma}\label[lemma]{phiequivariance}
\begin{enumerate}
    \item $\varphi$ is an injection, hence a closed embedding. 
    \item $\varphi\circ\theta'=\theta\circ\varphi$. 
\end{enumerate}  
\end{lemma}
\begin{proof}
\begin{enumerate}
    \item
    It suffices to show that $\varphi(Y')=e_{\mu}$ implies $Y'=e_{\mu'}$. From
    \[
    \varphi(Y')|_{\widetilde W'}=e_{\mu}|_{\widetilde W'}+\iota(Y'-e_{\mu'})\rho|_{\widetilde W'}=e_{\mu}|_{\widetilde W'},
    \]
    we deduce that $\iota(Y'-e_{\mu'})\rho|_{\widetilde W'}=0$. Note that the restriction  $\rho|_{\widetilde{W}'}\colon \widetilde{W}'\to \widetilde{W}'$ is an isomorphism. Therefore,
    \[
    \iota(Y'-e_{\mu'})=0,
    \]
    which implies that $Y'-e_{\mu'}=0$ as $\iota$ is injective. Hence, $\varphi$ is injective. Since $\varphi$ is an affine transformation, it is a closed embedding.
    \item Recall from \eqref{theta'def} that $\theta'=-\Ad(D')$. We have  $D'^{-1}=D'$ and $D^{-1}=D$ as $D^2=\id_{\widetilde{W}}$ by \eqref{Ddef}. Let $Y'=e_{\mu'}+A'\in T_{\mu'}$. Using \eqref{Diotarho}, we can compute that
    \begin{equation}
\varphi(\theta'(Y'))=\varphi(\theta'(e_{\mu'})+\theta'(A'))=e_{\mu}-\iota(D'A'D'^{-1})\rho=e_{\mu}-D\iota A'\rho D^{-1}=\theta(\varphi(Y')).
\end{equation}
\end{enumerate}
\end{proof}


Recall the closed embedding
\eqref{m0T} $\phi_{v,w}\colon \hM_0(v,w)\hookrightarrow T_{\mu}$ and the row and column removal in \Cref{rowremoval,columnremoval} $\psi\colon\hM_0(v',w')\xrightarrow[]{\sim}\hM_0(v,w)$.

\begin{proposition}\label[proposition]{removalembedding}
    We have a commutative diagram
\begin{equation}\label{removalcommutative}
\begin{tikzcd}
\hM_0(v',w') \arrow[r, hook, "\phi_{v',w'}"] \arrow[d, "\wr" , "\psi"']
& T_{\mu'} \arrow[d, "\varphi"] \\
\hM_0(v,w) \arrow[r, hook, "\phi_{v,w}"]
& T_{\mu}
\end{tikzcd}
\end{equation}
It follows that 
\[
\bar\varphi:=\varphi\big|_{T_{\lambda',\mu'}}\colon T_{\lambda',\mu'}\xrightarrow[]{\sim}T_{\lambda,\mu}.
\]
\end{proposition}
\begin{proof}
We treat row and column removal separately. We start with row removal. Suppose that we remove the $k$-th common row, with $\lambda_k=\mu_k=L$. According to the proof of \Cref{rowremoval}, we have $w'_L=w_L-1$ and $W_L=W'_L\oplus\C$. Consider
\[
\iota_L\colon W'_L \hookrightarrow W_L,\qquad \rho_L\colon W_L \twoheadrightarrow W'_L.
\]
Define
\[
\iota_j=\rho_j=\id_{W_j}\ j\neq L.
\]
These maps induce the inclusion $\iota$ and projection $\rho$ in \eqref{iotarhodef} on the corresponding copies of the framing spaces. 

Using \eqref{Yijbasis}, we give a block-wise representation of $\varphi_{\row}$. We have
\[
\begin{aligned}
\varphi_{\row}:T_{\mu'}&\hookrightarrow T_\mu,\\
Y'&\longmapsto Y,
\end{aligned}
\]
where
\[
(Y_{ij})_{i'j'}=
\begin{cases}
\id_{W_i},
& i=j,\ j'=i'+1,\\
\iota_i(Y'_{ij})_{i',j'}
\rho_j,
&i'=i,1\leq j'\leq\min(i,j),\\
0,&\text{otherwise}.
\end{cases}
\]
Recall that $\Lambda$ and $\Lambda'$ denote the moment maps associated with $M(v,w)$ and $M(v',w')$ respectively, as in \eqref{momentmap1}. Using \eqref{phidef} and \eqref{quiverrowmap}, it is easy to verify that 
 \[
\begin{tikzcd}
\Lambda^{-1}(0) \arrow[r, "\Phi_{v',w'}"] \arrow[d, "\wr" , "\Psi_{\row}"']
& T_{\mu'} \arrow[d, "\varphi_{\row}"] \\
(\Lambda')^{-1}(0) \arrow[r, "\Phi_{v,w}"]
& T_{\mu}
\end{tikzcd}
\]
is commutative as all path functions involving the removed framing summand in $W_L$ vanish because $v_L=0$ and the remaining path functions are unchanged. As we mentioned in the proof of \Cref{rowremoval}, the morphism $\Psi_{\mathrm{row}}$ is
$\mathrm{GL}(v)$-equivariant; hence, we obtain the commutative diagram
 \[
\begin{tikzcd}
\hM_0(v',w') \arrow[r, hook, "\phi_{v',w'}"] \arrow[d, "\wr" , "\psi_{\row}"']
& T_{\mu'} \arrow[d, "\varphi_{\row}"] \\
\hM_0(v,w) \arrow[r, hook, "\phi_{v,w}"]
& T_{\mu}
\end{tikzcd}
\]
According to \Cref{MVisothm}, the images of $\phi_{v',w'}$ and $\phi_{v,w}$ are $T_{\lambda',\mu'}$ and $T_{\lambda,\mu}$ respectively. Hence, we obtain
\[
\varphi_{\row}\big|_{T_{\lambda',\mu'}}\colon T_{\lambda',\mu'}\xrightarrow[]{\sim}T_{\lambda,\mu}.
\]

Next, we prove the commutativity of \eqref{removalcommutative} for removing the common first column. Define
\[
f_i\colon W_i'\xrightarrow[]{\sim} W_{i+1},\ i\geq 1.
\]
These maps induce the inclusion $\iota$ and projection $\rho$ in \eqref{iotarhodef} on the corresponding copies of the framing spaces $f_j^{(j')}\colon W_j'^{(j')}\xrightarrow[]{\sim} W_{j+1}^{(j'+1)}$. We have
\[
\iota|_{W_j'^{(h)}}=f_j^{(h)},
\qquad
\rho|_{W_i^{(h)}}=
\begin{cases}
0,&h=1,\\
\bigl(f_{i-1}^{(h-1)}\bigr)^{-1},&2\le h\le i.
\end{cases}
\]

Using \eqref{Yijbasis}, we  give a block-wise representation of $\varphi_{\col}$. We have
\[
\begin{aligned}
\varphi_{\col}:T_{\mu'}&\hookrightarrow T_\mu,\\
Y'&\longmapsto Y,
\end{aligned}
\]
where
\[
(Y_{ij})_{i'j'}=
\begin{cases}
\id_{W_i},
& i=j,\ j'=i'+1,\\
f_{i-1}(Y'_{i-1,j-1})_{i'-1,j'-1}
(f_{j-1})^{-1},
&i'=i,\ 2\leq j'\leq\min(i,j),\ i,j\geq 2 \\
0,&\text{otherwise}.
\end{cases}
\]

By the proof of \Cref{columnremoval}, we have $v_1=0,\ v'_i=v_{i+1}$. All path functions passing through vertex $1$ vanish, while the remaining path functions agree after reindexing. The rest of the proof is identical to the $\varphi_{\row}$ case. One verifies \eqref{removalcommutative} is commutative with the help of \eqref{quivercolumnmap} and \eqref{phidef}. 
\end{proof}

As a corollary of \Cref{phiequivariance} and \Cref{removalembedding}, we have the following.
\begin{corollary}\label[corollary]{signediso}
   If the compatible triple $(\lambda',\mu',\theta_{\varepsilon'})$ is obtained from the compatible triple $(\lambda,\mu,\theta_{\varepsilon})$ via a sequence of signed rows column removal as in \Cref{simsigrow,simsigcol}, then we have
   \begin{equation}\label{signedisoeqn}
       T_{\lambda,\mu}^{\theta_{\varepsilon}}\simeq T_{\lambda',\mu'}^{\theta_{\varepsilon'}}.
   \end{equation}
\end{corollary}
\begin{proof}
It suffices to prove the statement for a single removal and then iterate. By \Cref{removalembedding}, we have $\bar{\varphi}=\varphi\big|_{T_{\lambda',\mu'}}\colon T_{\lambda',\mu'} \xrightarrow[]{\sim} T_{\lambda,\mu}$. According to \Cref{phiequivariance}, we have $\varphi\circ\theta_{\varepsilon'}=\theta_{\varepsilon}\circ\varphi\colon T_{\mu'}\to T_{\mu}$. It follows that
\[
\bar\varphi\circ\theta_{\varepsilon'}=\theta_{\varepsilon}\circ\bar\varphi\colon T_{\lambda',\mu'}\xrightarrow[]{\sim} T_{\lambda,\mu},
\]
as $\theta_{\varepsilon}$ and $\theta_{\varepsilon'}$ restrict to $T_{\lambda,\mu}$ and $T_{\lambda',\mu'}$ respectively. Thus $\bar\varphi$ restricts to an isomorphism
\[
    T_{\lambda',\mu'}^{\theta_{\varepsilon'}}
    \xrightarrow{\sim}
    T_{\lambda,\mu}^{\theta_\varepsilon}
\]
of scheme-theoretic fixed-point loci.
\end{proof}

\begin{remark}\label[remark]{threecasesremark}
By \Cref{signediso}, to classify $T_{\lambda,\mu}^{\theta}$, it suffices to consider the three families of $\lambda>\mu$ in \Cref{codim4threecases}. 

In case (\ref{codim4case1}), $\lambda=(n)>\mu=(n-2,2)$. Sekiguchi described the Slodowy fixed-point slices $(S_{\mu}\cap\bO_{\lambda})^{\theta}$ \cite[Propositions 3.8 and 3.10, Tables IV and V]{Sekiguchi}. The fixed-point locus $T_{\lambda,\mu}^{\theta}$ from the Mirkovi{\'c}--Vybornov slice is actually isomorphic to $(S_{\mu}\cap\bO_{\lambda})^{\theta}$ as we have $S_{\mu}\cap\bO_{\lambda}\simeq\hM_0(v,w) \simeq T_{\lambda,\mu}$ by \cite[Theorem 8]{Maffei} and \Cref{MVisothm}.

In case (\ref{codim4case3}), $\lambda=(m,n,k)>\mu=(m-1,n+1,k-1,1)$. Recall that $T_{\lambda,\mu}\simeq \tA_{k-1}\times\tA_{m-n-1}$ is the product of two Kleinian singularities. Under \Cref{MVisothm}, we have
\begin{equation}
    \phi_{v,w}\colon\hM_0(v,w)\to T_{\lambda,\mu}.
\end{equation}
By the proof of \Cref{codim4threecases}, we have 
\[
v_k=v_{k+1}=\cdots=v_n=0.
\]
Therefore, $(X_{ij})_{i'j'}=q_{i\la j'}p_{j'\la j}=0$ for $i\in\{1, \cdots, k-1\}$ and $j\in\{n+1, \cdots, m-1\}$ or vice versa. 
Set 
\[
\widetilde{W}_1:=\bigoplus_{1\leq j'\leq j'\leq j}W_{j}^{(j')},\ \widetilde{W}_2:=\bigoplus_{n+1\leq j'\leq j\leq m-1}W_{j}^{(j')}
\]
Then the image
\[
\phi([a,b,p,q])=\begin{pmatrix}
    X_1 & 0 \\
    0 & X_2\\
\end{pmatrix}
\]
are block diagonal, where $X_1\colon \widetilde{W}_1\to \widetilde{W}_1,\ X_2\colon \widetilde{W}_2\to \widetilde{W}_2$. Recall that $\theta=-\Ad(D)$, as in \eqref{sigmadef}, is the negative of the adjoint action of a diagonal matrix $D$, so $\theta$ preserves the block decomposition of the matrix $X$. Define $\theta_s=-\Ad(D)|_{\widetilde W_s},\ s=1,2$. Then we have
\[
T_{\lambda,\mu}^{\theta}=\tA_{k-1}^{\theta_1}\times\tA_{m-n-1}^{\theta_2},
\]
is the product of two fixed-point loci of Kleinian singularities under anti-Poisson involutions, each of which is described in \cite[Corollary 3.13; see also \S 10]{Hulift}.
    
We therefore focus on case (\ref{codim4case2}), $\lambda=(m,n)>\mu=(m-1,n,1)$ in the rest of the paper. We describe $T_{\lambda,\mu}$ in \Cref{invariantring} and its fixed-point locus $T_{\lambda,\mu}^{\theta}$ in \Cref{fixedptring}; see \Cref{fixedlocitable}. 
\end{remark}

\section{The coordinate ring for the degeneration $(m,n)>(m-1,n,1)$}\label{invariantringsection}

\subsection{Determinantal varieties}\label{detreview}
We review determinantal varieties and the first and second fundamental theorems of invariant theory, following \cite[\S2.2--2.3]{ACGHcurve}. These results will be used in the proof of \Cref{invariantring}.

Let $N(r,s)$ be the variety of $r\times s$ complex matrices, and, for
$0\leq k\leq\min(r,s)$, denote by $N_k(r,s)$ the locus of matrices of rank at most $k$. Let $D_k=\C[N_k(r,s)]$ denote the coordinate ring of $N_k(r,s)$. Consider the action of $\GL_k(\C)$ on $N(r,k)\times N(k,s)$ given by 
\begin{equation*}\label{GLkaction}
    g\cdot(B,C)=(Bg^{-1},gC).
\end{equation*}
Let $S$ be the coordinate ring of $N(r,k)\times N(k,s)$. Matrix multiplication yields a map
\begin{equation}\label{matrixmultiplication}
   \varphi\colon N(r,k) \times N(k,s) \to N(r,s),\ \qquad (B,C)\mapsto BC.
\end{equation}


\begin{theorem}\cite[\S2.2--2.3]{ACGHcurve}\label{FTIT}
\begin{enumerate}
    \item The variety $N_k(r,s)$ is an irreducible closed subvariety of $N(r,s)$ with $\dim N_k(r,s)=k(r+s-k)$. 
    
    \item First Fundamental Theorem of Invariant Theory (FFT). 
    The morphism $\varphi$ in \cref{matrixmultiplication} is $\GL_k(\C)$-invariant, has image $N_k(r,s)$, and induces an isomorphism 
    \[
    \varphi^*\colon D_k\xlongrightarrow[]{\sim} S^{\GL_k(\C)}.
    \]
    In particular, \(D_k\) is a normal domain.
    
    \item Second Fundamental Theorem of Invariant Theory (SFT). The ideal of $N_k(r,s)$ in the affine coordinate ring of $N(r,s)$ is generated by the $(k+1) \times (k+1)$ minors of $r\times s$ matrix.
\end{enumerate}
\end{theorem}

\subsection{Quiver variety realization of the slice $T_{\lambda,\mu}$}\label{quiverrealization}

We focus on (\ref{codim4case2}) of \Cref{codim4threecases}, $\lambda=(m,n)>\mu=(m-1,n,1),\ 1\leq n\leq m-1$, in light of \Cref{threecasesremark}. We give a presentation for the coordinate ring $\C[T_{\lambda,\mu}]$; see \Cref{invariantring}. We set up as in \Cref{typeAquiversubsection}.

\begin{figure}[ht]
\begin{tikzpicture}[
      >=Stealth,
      gauge/.style={circle,draw,minimum size=7mm,inner sep=0pt},
      framing/.style={rectangle,draw,minimum size=7mm,inner sep=0pt}]

       \node[gauge] (v1) at (1,0) {$1$};
       \node[gauge] (v2) at (2.5,0) {$1$};
       \node (vi) at (4,0) {$\cdots$};
       \node[gauge] (vn-1) at (5.5,0) {$1$};
       \node[gauge] (vn) at (7,0) {$1$};
       \node[gauge] (vn+1) at (8.5,0) {$1$};
       \node (vj) at (10,0) {$\cdots$};
       \node[gauge] (vm-2) at (11.5,0) {$1$};
       \node[gauge] (vm-1) at (13,0) {$1$};

       \node[framing] (w1) at (1,1.5) {$1$};
       \node[framing] (wn) at (7,1.5) {$1$};
       \node[framing] (wm-1) at (13,1.5) {$1$};

       \node at (1,-0.7) {$V_1$};
       \node at (2.5,-0.7) {$V_2$};
       \node at (5.5,-0.7) {$V_{n-1}$};
       \node at (7,-0.7) {$V_n$};
       \node at (8.5,-0.7) {$V_{n+1}$};
       \node at (11.5,-0.7) {$V_{m-2}$};
       \node at (13,-0.7) {$V_{m-1}$};
       \node at (1,2.2) {$F_1$};
       \node at (7,2.2) {$F_2$};
       \node at (13,2.2) {$F_3$};

       \node at (1.75,0.3) {$a_1$}; 
       \node at (1.75,-0.3) {\textcolor{mygreen}{$b_1$}};
       \node at (3.25,0.3) {$a_2$}; 
       \node at (3.25,-0.3) {\textcolor{mygreen}{$b_2$}};
       \node at (4.75,0.3) {$a_{n-2}$}; 
       \node at (4.75,-0.3) {\textcolor{mygreen}{$b_{n-2}$}};
       \node at (6.25,0.3) {$a_{n-1}$}; 
       \node at (6.25,-0.3) {\textcolor{mygreen}{$b_{n-1}$}};
       \node at (7.75,0.3) {$a_n$}; 
       \node at (7.75,-0.3) {\textcolor{mygreen}{$b_n$}};
       \node at (9.25,0.3) {$a_{n+1}$}; 
       \node at (9.25,-0.3) {\textcolor{mygreen}{$b_{n+1}$}};
       \node at (10.75,0.3) {$a_{m-3}$}; 
       \node at (10.75,-0.3) {\textcolor{mygreen}{$b_{m-3}$}};
       \node at (12.25,0.3) {$a_{m-2}$}; 
       \node at (12.25,-0.3) {\textcolor{mygreen}{$b_{m-2}$}};

       \node at (0.7,0.8) {$p_1$};
       \node at (1.3,0.8) {\textcolor{mygreen}{$q_1$}};
       \node at (6.7,0.8) {$p_2$};
       \node at (7.3,0.8) {\textcolor{mygreen}{$q_2$}};
       \node at (12.7,0.8) {$p_3$};
       \node at (13.3,0.8) {\textcolor{mygreen}{$q_3$}};

       \draw[->] ([xshift=-2pt]w1.south)--([xshift=-2pt]v1.north);
       \draw[->,mygreen] ([xshift=2pt]v1.north)--([xshift=2pt]w1.south);
       \draw[->] ([xshift=-2pt]wn.south)--([xshift=-2pt]vn.north);
       \draw[->,mygreen] ([xshift=2pt]vn.north)--([xshift=2pt]wn.south);
       \draw[->] ([xshift=-2pt]wm-1.south)--([xshift=-2pt]vm-1.north);
       \draw[->,mygreen] ([xshift=2pt]vm-1.north)--([xshift=2pt]wm-1.south);

       \foreach \a/\b in {v1/v2,v2/vi,vi/vn-1,vn-1/vn,vn/vn+1,vn+1/vj,vj/vm-2,vm-2/vm-1}{%
        \draw[->] ([yshift=2pt]\a.east)--([yshift=2pt]\b.west);
        \draw[->,mygreen] ([yshift=-2pt]\b.west)--([yshift=-2pt]\a.east);
      }
    \end{tikzpicture}
    \caption{The quiver variety $\hM_0(v,w)\simeq T_{\lambda,\mu}$, where $\lambda=(m,n)>\mu=(m-1,n,1)$}
    \label{quivercase2}
\end{figure}
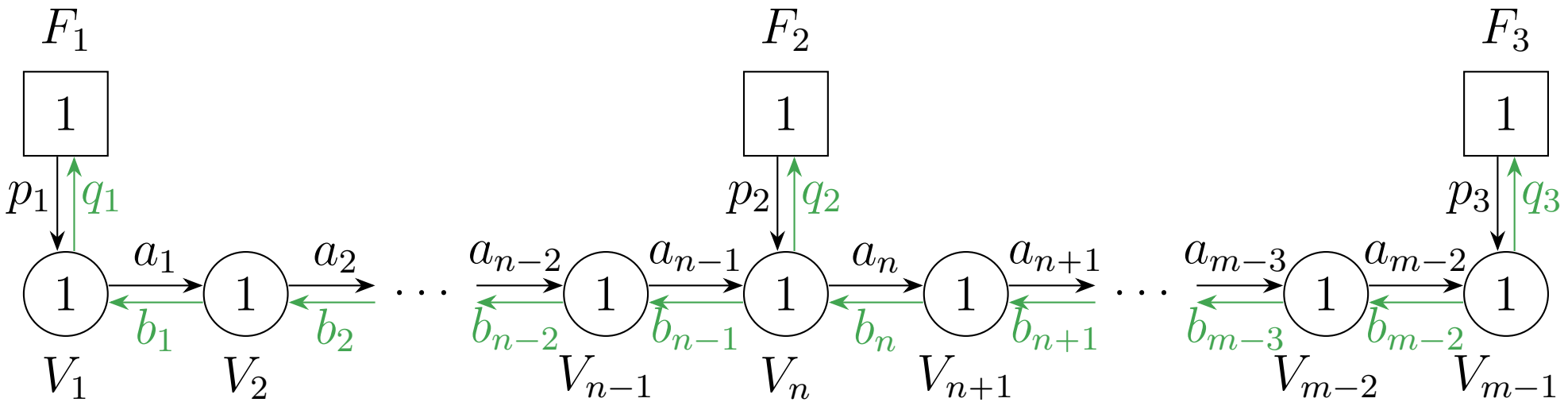

By \Cref{MVisothm}, we have the isomorphism $\phi_{v,w}\colon \hM_0(v,w)\xrightarrow[]{\sim} T_{\lambda,\mu}$ as a Nakajima quiver variety, where
\[
v_i=\sum_{1\leq j\leq i}(\mu^t-\lambda^t)_j=\begin{cases}
   1,\ 1\leq i\leq m-1, \\
   0,\ i=m.
\end{cases}
\]
and 
\[
w_i=\#\{j\mid\mu_j=i\}=\delta_{i,1}+\delta_{i,n}+\delta_{i,m-1}.
\]
Note that $v_m=w_m=0$; hence from now on, we change the vertex set $\{1,\cdots,m\}$ to $\{1,\cdots,m-1\}$.

Let $F_r,\ r=1,2,3$ be $1$-dimensional vector spaces. Define
\[
i_1=1,\ i_2=n,\ i_3=m-1.
\]
Define the framing spaces by
\begin{equation}\label{WFi}
   W_i=\bigoplus_{\substack{1\le r\le 3\\ i_r=i}}F_r,\ 1\le i\le m-1.
\end{equation}
This convention also covers the cases $n=1$ and $n=m-1$, when different $F_r$'s are attached to the same vertex. We depict the corresponding quiver when $1<n<m-1$ in \Cref{quivercase2}. The quiver for $n=1$ or $n=m-1$ will be similar. For example, when $n=1,\ m>2$, $V_1=V_n$, we have $W_1=F_1\oplus F_2$ are both attached to the vertex $v_1$.


The representation space is
\[
M(v,w)=\bigoplus_{i=1}^{m-2}(\Hom(V_i,V_{i+1})\oplus\Hom(V_{i+1},V_i))\bigoplus_{r=1}^3(\Hom(F_r,V_{i_r})\oplus\Hom(V_{i_r},F_r)),
\]

An element in $M(v,w)$ is a quadruple $(a,b,p,q)$ with
\begin{equation}
    \begin{aligned}
        a=(a_i)_{1\leq i\leq m-2}\in\bigoplus_{i=1}^{m-2}\Hom(V_i,V_{i+1}),&\qquad b=(b_i)_{1\leq i\leq m-2}\in\bigoplus_{i=1}^{m-2}\Hom(V_{i+1},V_i), \\
        p=(p_1,p_2,p_3)\in\bigoplus_{r=1}^3\Hom(F_r,V_{i_r}),&\qquad q=(q_1,q_2,q_3)\in\bigoplus_{r=1}^3\Hom(V_{i_r},F_r).
    \end{aligned}
\end{equation}
The group $\GL(v)=\prod_{i=1}^{m-1}\GL(V_i)$ acts on $M(v,w)$ naturally with the moment map $\Lambda=(\Lambda_i)_{1\leq i\leq m-1}\colon M(v,w)\to\gl(v)$, where
\begin{equation}
\begin{aligned}
\Lambda_i=a_{i-1}b_{i-1}-b_i a_i+\delta_{i,1}p_1q_1+\delta_{i,n}p_2q_2+\delta_{i,m-1}p_3q_3.
\end{aligned}
\end{equation}
We assume $a_0=b_0=a_{m-1}=b_{m-1}=0$ if needed, as we commented after \eqref{momentmap1}. The ADHM equation $\Lambda=0$ is equivalent to 
\begin{equation}\label{momentmap}
    \begin{aligned}
        p_1q_1&=a_ib_i,\ 1\leq i\leq n-1,\\
        -p_{3}q_{3}&=a_ib_i,\ n\leq i\leq m-2, \\
        p_1q_1&+p_{3}q_{3}+p_2q_2=0.\\
    \end{aligned}
\end{equation}
Recall that we have $\hM_0(v,w)=\Lambda^{-1}(0)\gitquo\GL(v)=\Spec\C[\Lambda^{-1}(0)]^{\GL(v)}$. 
According to \eqref{bootpathdef}, for $i_r\geq j$, define
\[
 p_{j\la F_r}:\stackrel{\text{def}}{=}b_{j}\cdots b_{i_r-1}p_r\colon F_r \to V_j \quad \text{and} \quad q_{F_r\la j}:\stackrel{\text{def}}{=}q_{r}a_{i_r-1}\cdots a_i\colon V_j \to F_r
 \]
Recall the ``boot-shaped'' path defined in \eqref{bootlinearmap}
\[
q_{F_s\leftarrow j}p_{j\leftarrow F_r}:F_r\to F_s,
\qquad 1\leq j\leq\min(i_r,i_s).
\]
As in \Cref{bootremark}, we set the notation $p_{i_r\to F_r}=p_r,\ q_{F_r\to i_r}=q_r$. 

Since $\dim F_i=1$, the path $q_{F_s\leftarrow j}p_{j\leftarrow F_r}\colon F_r\to F_s$ can already be viewed as a function, and we do not need to further take linear forms as in \Cref{bootgenerator}.
Consider the following maps between $1$-dimensional vector spaces, which are viewed as functions:
\begin{equation}\label{xyzdef}
    \begin{aligned}
        z_1:&=q_1p_1\colon F_1\to F_1,\quad z_3:=q_2p_2\colon F_2\to F_2,\quad z_2:=q_{3}p_{3}\colon F_{3}\to F_{3} \\
        x_1:&=q_{F_2\la 1}p_1\colon F_1\to F_2,\quad x_2:=q_{F_3\la n}p_2\colon F_2\to F_{3},\quad x_3:=q_{F_3\la 1}p_1\colon F_1\to F_{3}, \\
        y_1:&=q_1p_{1\la F_2}\colon F_2\to F_1,\quad y_2:=q_2p_{n\la F_3}\colon F_{3}\to F_2,\quad         y_3:=q_1p_{1\la F_3}\colon F_{3}\to F_1. \\
    \end{aligned}
\end{equation}

\subsection{The coordinate ring $\C[\hM_0(v,w)]$}

We give a presentation of the coordinate ring $\C[\hM_0(v,w)]$ in this section.

\begin{lemma}\label{generatorlemma}
   The functions $x_1,x_2,x_3,y_1,y_2,y_3,z_1,z_2$ generate $\C[\hM_0(v,w)]$.
\end{lemma}
\begin{proof}

According to \cite[Theorem 2.2.1]{MVComparison}, the coordinate algebra $\C[\hM_0(v,w)]$ is generated by $\left\{q_{F_s\la j} p_{j\la F_r} \middle| r=1,2,3,\ 1\leq j\leq \min(i_r,i_s) \right\}$. It is clear that $x_1,x_2,x_3,y_1,y_2,y_3,z_1,z_2\in \C[\hM_0(v,w)]$. First observe that $z_1+z_2+z_3=0$, therefore $z_3$ is redundant. When $r=1$ or $s=1$, we must have $j=1$ in $q_{F_s\la j} p_{j\la F_r}$, where we recover the functions $z_1,x_1,x_3,y_1,y_3$.

Next, consider $(r,s)=(2,2)$. For $q_{F_2\la j} p_{j\la F_2}$, we have $1\leq j\leq n$. Using the moment map \eqref{momentmap} iteratively, we obtain that 
\[
q_{F_2\la j} p_{j\la F_2}=(q_1p_1)^{n-j}(q_2p_2)=z_1^{n-j}z_3.
\]
    
The case $(r,s)=(3,3)$ is similar, one has \[
    q_{F_3\la j} p_{l\la F_3}=\begin{cases}
        (q_{3}p_{3})^{m-j}=(-1)^{m-j-1}z_2^{m-j},\quad &n\leq j\leq m-1, \\
        (q_1p_1)^{n-j}(q_{3}p_{3})^{m-n}=(-1)^{m-n-1}z_1^{n-j}z_2^{m-n},\quad &1\leq j\leq n-1.
    \end{cases}
    \]

    Lastly, we consider $(r,s)=(2,3)$. We have
    \[
    q_{F_3\la j} p_{j\la F_2}=z_1^{n-j}x_2,\ 1\leq j\leq n.
    \]
    For the case $(r,s)=(3,2)$, we have 
    \[
    q_{F_3\la l} p_{l\la F_2}=z_1^{n-j}y_2,\ 1\leq j\leq n.
    \]
    Therefore, $x_1,x_2,x_3,y_1,y_2,y_3,z_1,z_2$ generates $\C[\hM_0(v,w)]$
\end{proof}

Define the following matrix
\begin{equation}\label{Mdef}
    M_{\lambda,\mu}=\begin{pmatrix}
        z_1^{n}&y_1&y_3\\
        x_1&-(z_1+z_2)&y_2\\
        x_3&x_2&(-1)^{m-n-1}z_2^{m-n}
      \end{pmatrix},
\end{equation}
and let $I_2(M_{\lambda,\mu})\subset\C[M_{\lambda,\mu}]$ denote the ideal generated by $2\times2$ minors of $M_{\lambda,\mu}$.
    
\begin{lemma}\label{relationlemma}
    The set of relations defined by $I_2(M_{\lambda,\mu})$ is satisfied in $\C[\mathfrak{M}_0(v,w)]$
\end{lemma}
\begin{proof}
There are $\binom{3}{2}\binom{3}{2}=9$ relations defined by $I_2(M_{\lambda,\mu})$, and we verify them one by one. Note that $a_i,b_i,p_r,q_r$ are all numbers, so we can permute their position in a product freely as we like.
\begin{equation*}
    \begin{aligned}
        x_1y_1&=q_{F_2\la 1}p_1q_1p_{1\la F_2}=(q_2p_2)\prod_{i=1}^{n-1}(a_ib_i)(p_1q_1)=-(z_1+z_2)z_1^n, \\
        x_3y_1&=q_{F_3\la 1}p_1q_1p_{1\la F_2}=\prod_{i=1}^{n-1}(a_ib_i)(p_1q_1)q_{F_3\la n}p_2=z_1^nx_2, \\
        x_1x_2&=p_2q_2x_3=-(z_1+z_2)x_3, \\
        x_1y_3&=q_{F_2\la 1}p_1q_1p_{1\la F_3}=p_1q_1\prod_{i=1}^{n-1}(a_ib_i)y_2=z_1^ny_2, \\
        x_3y_3&=(p_1q_1)\prod_{i=1}^{m-2}(a_ib_i)(p_{3}q_{3})=(-1)^{m-n-1}z_1^nz_2^{m-n}, \\
        x_3y_2&=x_1\prod_{i=n}^{m-2}(a_ib_i)(q_{3}p_{3})=(-1)^{m-n-1}z_2^{m-n}x_1, \\
        y_1y_2&=(p_2q_2)y_3=-(z_1+z_2)y_3, \\
        x_2y_3&=\prod_{i=n}^{m-2}(a_ib_i)(p_{3}q_{3})y_1=(-1)^{m-n-1}z_2^{m-n}y_1, \\
        x_2y_2&=(p_2q_2)\prod_{i=n}^{m-2}(a_ib_i)(p_{3}q_{3})=-(z_1+z_2)(-1)^{m-n-1}z_2^{m-n}. \\
        \end{aligned}
    \end{equation*}
    Note that we interpret $\prod_{i=i'}^{i''}=1$ for $i''<i'$, i.e. empty products.
\end{proof}

The following simple fact about localization will be very useful in the proofs of \Cref{Ruvlemma} and \Cref{invariantring}.

\medskip

\noindent $(*)$\quad Let $R$ be a finitely generated integral domain over $\C$ and $h\in R$ a nonzero element. Let $R_h=R[h^{-1}]$ denote the localization. Then $R\hookrightarrow R_h$ and $\dim R=\dim R_h$.
\smallskip

\begin{lemma}\label[lemma]{Ruvlemma}
    Let $R$ be a finitely generated algebra over $\C$ and assume $R$ is an integral domain, Let $f\in R$ be a nonzero element. Define
    \begin{equation}
        S=R[u,v]/(uv-f).
    \end{equation}
    Then $S$ is an integral domain with $\dim S=\dim R+1$.
\end{lemma}
\begin{proof}
We first show that $u$ is a nonzero divisor in $S$. We prove by contradiction. If $u$ is a zero divisor in $S$, then we have $g(u,v),h(u,v)\in\R[u,v]$ such that
\begin{equation}\label{ugh}
    ug(u,v)=(uv-f)h(u,v) \in R[u,v],
\end{equation}
Setting $u=0$, we obtain
\[
0=-fh(0,v) \in R[v].
\]
We have $R$ is an integral domain by assumption, so does $R[v]$. We also have $f\neq 0$. Therefore, $h(0,v)=0 \in R[v]$, which implies that $u|h(u,v)$. Therefore, there exists $h_1(u,v)\in R[u,v]$ such that $h(u,v)=uh_1(u,v)$. Plugging into \eqref{ugh}, we obtain that
\[
ug(u,v)=(uv-f)uh_1(u,v) \in R[u,v].
\]
As $R[u,v]$ is integral, we can cancel out the nonzero divisor $u\neq 0$, and we obtain 
\[
g=(uv-f)h_1 \in R[u,v],
\]
i.e. $g=0$ in $S=R[u,v]/(uv-f)$. 

Therefore, $u$ is not a zero divisor in $S$. Hence we have $S\hookrightarrow S_u$, where $S_u$ denotes the localization. Moreover, we have
\[
S_u=S[u^{-1}]\simeq R[u,v,u^{-1}]/(uv-f)\simeq R[u,u^{-1}]=R[u]_u.
\]
By assumption, $R$ is an integral domain. Therefore, $S_u\simeq R[u,u^{-1}]$ is also integral. As $S\hookrightarrow S_u$, we have that $S_u$ also an integral domain as $S\hookrightarrow S_u$. Since both $S$ and $R[u]$ are integral domains, by \cite[Proposition 2.5.19]{QingLiu}, we have
    \[
    \dim S=\dim S_u=\dim R[u]_u=\dim R[u]=\dim R+1.
    \]
\end{proof}

Recall the degeneration $\lambda=(m,n)>\mu=(m-1,n,1)$ in (\ref{codim4case2}) of \Cref{codim4threecases}.

\begin{proposition}\label[proposition]{invariantring}
For the pair of partitions $\lambda=(m,n)>\mu=(m-1,n,1)$ with $1\leq n\leq m-1$, we have
   \[
    T_{\lambda,\mu}\simeq\mathfrak{M}_0(v,w)\simeq\Spec\C[x_1,x_2,x_3,y_1,y_2,y_3,z_1,z_2]/I_2(M_{\lambda,\mu}),
   \]
   where the generators $x_i,y_j,z_r$ are defined in \eqref{xyzdef} and $M_{\lambda,\mu}$ is defined in \eqref{Mdef}, and the ideal $I_2(M_{\lambda,\mu})$ is generated by $2\times2$ minors of $M_{\lambda,\mu}$.
\end{proposition}


\begin{proof}

By \Cref{MVisothm}, we have the isomorphism $\varphi_{v,w}\colon \mathfrak{M}_{0}(v,w)\xrightarrow[]{\sim}T_{\lambda,\mu}$. 

  From \Cref{generatorlemma,relationlemma}, we know that the eight functions $x_1,x_2,x_3,y_1,y_2,y_3,z_1,z_2$ in generate $\C[\mathfrak{M}_0(v,w)]$ and the relations given by $I_2(M_{\lambda,\mu})$ are satisfied in $\C[\mathfrak{M}_0(v,w)]$. Therefore, we get a surjective homomorphism
    \begin{equation}\label{surj}
        B:=\C[x_1,x_2,x_3,y_1,y_2,y_3,z_1,z_2]/I_2(M_{\lambda,\mu})\twoheadrightarrow \C[\hM_{0}(v,w)].
    \end{equation}

We have $\mathfrak{M}_{0}(v,w)\simeq T_{\lambda,\mu}$ is normal \cite{KPnormal}, so the right-hand side of \eqref{surj} is an integral domain of dimension $4$ by \Cref{codim4threecases}. Next, we show that $B$ on the left-hand side of \eqref{surj} is also an integral domain of dimension $4$, so that \eqref{surj} has to be an isomorphism.

Define a $3\times 3$ matrix 
    \[
    N=\begin{pmatrix}
        t_1 & x_1 & x_3 \\
        y_1 & t_3 & x_2 \\
        y_3 & y_2 & t_2
    \end{pmatrix},
    \]
and $A:=\C[N]/I_2(N)$. By (1) of \Cref{FTIT}, $A$ is a normal domain of dimension $1\times (3+3-1)=5$. We have
\begin{equation}
    \begin{aligned}
    B=&A[z_1,z_2]/(t_1-z_1^n,t_2-(-1)^{m-n-1}z_2^{m-n},t_3+(z_1+z_2))
    \end{aligned}
\end{equation}
According to the First Fundamental Theorem of Invariant Theory in  \Cref{FTIT}, we have
\begin{equation}
\begin{aligned}
    A&\xrightarrow[]{\sim}\C\Big[\begin{pmatrix}
        u_1 \\ u_3 \\ u_2
    \end{pmatrix},\begin{pmatrix}
        v_1 & v_3 & v_2
    \end{pmatrix}\Big]^{\C^*} \\
    N_{ij}&\mapsto u_iv_i, \\
\end{aligned}
\end{equation}
where $g\in\GL_1(\C)\simeq\C^*$ acting on $(u,v)$ by
\[
g\cdot(u,v)=(ug^{-1},gv).
\]
Assume $\C^*$-acts trivially on $z_1,z_2$. Set
\[
I=(u_1v_1-z_1^n,u_2v_2-(-1)^{m-n-1}z_2^{m-n},u_3v_3+z_1+z_2)\subset A[z_1,z_2].
\]
Then $I$ is a $\C^*$-invariant ideal. We have
\begin{equation}\label{Balternate}
    \begin{aligned}
        B&=A[z_1,z_2]/I \\
        &\simeq \C[u_1,u_2,u_3,v_1,v_2,v_3]^{\C^*}[z_1,z_2]/I \\
        &=\C[u_1,u_2,u_3,v_1,v_2,v_3,z_1,z_2]^{\C^*}/I \\
        &\xlongequal[I\ \text{ is }\mathbb C^*\text{-invariant}]{\C^*\text{ is reductive}}\big(\C[u_1,u_2,u_3,v_1,v_2,v_3,z_1,z_2]/I\big)^{\C^*} \\
    \end{aligned}
\end{equation}
Define the following rings iteratively
\begin{equation}\label{B123}
    \begin{aligned}
        B_1&:=\C[z_1,z_2][u_1,v_1]/(u_1v_1-z_1^n) \\
        B_2:&=B_1[u_2,v_2]/(u_2v_2-(-1)^{m-n-1}z_2^{m-n}). \\
        B_3:&=B_2[u_3,v_3]/(u_3v_3+z_1+z_2). 
    \end{aligned}
\end{equation}
Then we have $B\simeq B_3^{\C^*}$. We apply \Cref{Ruvlemma} to the rings in \eqref{B123} iteratively. We start from the integral domain $\C[z_1,z_2]$ and the nonzero element in $z_1^n\in\C[z_1,z_2]$. By \Cref{Ruvlemma}, $B_1=\C[z_1,z_2][u_1,v_1]/(u_1v_1-z_1^n)$ is integral with $\dim B_1=\dim \C[z_1,z_2]+1=2+1=3$. Next, apply \Cref{Ruvlemma} to the integral domain $B_1$ and the nonzero element $(-1)^{m-n-1}z_2^{m-n}\in B_1$, we obtain $B_2$ is an integral domain with $\dim B_2=\dim B_1+1=4$. Similarly, $B_3$ is an integral domain with $\dim B_3=\dim B_2+1=5$. As $B\simeq B_3^{\C^*}$ by \eqref{Balternate}, we know that $B$ is also an integral domain.

Next, we show that $\dim B=4$. Set $s:=u_1v_1u_2v_2u_3v_3\in B_3^{\C^*}\simeq B$. We have 
\[
s=u_1v_1u_2v_2u_3v_3=-(-1)^{m-n-1}z_1^n z_2^{m-n}(z_1+z_2) \in B
\]
Note that $0\neq -(-1)^{m-n-1}z_1^n z_2^{m-n}(z_1+z_2)\in\C[z_1,z_2]\hookrightarrow B_1\hookrightarrow B_2\hookrightarrow B_3$. Therefore $0\neq s$.

We consider the localization
\begin{equation}
\begin{aligned}
     B_{s}=B[s^{-1}]&\xlongequal{\eqref{Balternate}}\big(\C[u_1,u_2,u_3,v_1,v_2,v_3,z_1,z_2,s^{-1}]/I\big)^{\C^*}\\
     &=\big(\C[u_1^{\pm 1},u_2^{\pm 1},u_3^{\pm 1},v_1^{\pm 1},v_2^{\pm 1},v_3^{\pm 1},z_1^{\pm 1},z_2^{\pm 1},(z_1+z_2)^{-1}]/I\big)^{\C^*}\\
     &=(\C[u_1^{\pm 1},u_2^{\pm 1},u_3^{\pm 1},z_1^{\pm 1},z_2^{\pm 1},(z_1+z_2)^{-1}])^{\C^*}\\
     &=\C[\big(\frac{u_1}{u_2}\big)^{\pm 1},\big(\frac{u_2}{u_3}\big)^{\pm 1},z_1^{\pm 1},z_2^{\pm 1},(z_1+z_2)^{-1}].
\end{aligned}
\end{equation}
Since $B$ is integral, we obtain that 
\[
\dim B=\dim B_s=\dim \C\big[\big(\frac{u_1}{u_2}\big)^{\pm 1},\big(\frac{u_2}{u_3}\big)^{\pm 1},z_1^{\pm 1},z_2^{\pm 1},(z_1+z_2)^{-1}\big]=\dim \C[\frac{u_1}{u_2},\frac{u_2}{u_3},z_1,z_2]=4.
\]
Therefore, $B$ is an integral domain dimension $4$, and it follows that the surjective homomorphism \eqref{surj} is an isomorphism.
\end{proof}

\begin{remark}\label[remark]{boundaryremark}
\begin{enumerate}
    \item When $n=1=m-1$, we have a unique vertex $V_1$ and the framing space is $W_1=F_1\oplus F_2\oplus F_3$, attaching to the vertex $1$. In this case, the presentation in \Cref{invariantring} recovers the minimal nilpotent orbit closure $a_2=\bO(\sl_3(\C))$.
    \item The presentation of $\C[T_{\lambda,\mu}]$ in \Cref{fixedptring} also shows up in Nagaoka's classification of $4$-dimensional affine hypertoric varieties \cite[Theorem 1.4]{Nagaokahypertoric}, where it was denoted as $\overline{\OO_{\min}}(n,1,m-n)$. \cite[Example 2.21]{Nagaokahypertoric} also explains the connection between hypertoric varieties associated with graphs and Nakajima's framed quiver varieties. We give a direct proof here through the framework of Nakajima quiver varieties, identifying the generators of $\C[T_{\lambda,\mu}]$ with the ``boot-shaped'' quiver-path functions explicitly. This description also allows us to determine the induced $\theta$-action on the generators and compute the fixed-point loci; see \Cref{mainthm} and \Cref{fixedptring}.

    
    


\end{enumerate}
\end{remark}

\section{Involutions of quiver varieties and description of fixed-point loci}\label{AIIIinvolution}
Recall from \Cref{quiverrealization}, we have $\varphi_{v,w}\colon \hM_0(v,w)\xrightarrow[]{\sim}T_{\lambda,\mu}$ for $\lambda=(m,n)>\mu=(m-1,n,1)$, where $v_i=1,\ 1\leq i\leq m-1$, and $w_i=\delta_{1,i}+\delta_{n,i}+\delta_{m-1,i}$. 

Let $\dmu=(\mu,\epsilon)$ be a signed Young diagram, where $\epsilon=(\epsilon_3,\epsilon_2,\epsilon_1)$ is an array of signs with $\epsilon_r\in\{\pm 1\}$ encoding the first the signs of the first column of $\dmu$. Note that we used $\varepsilon=(\varepsilon_1,\cdots,\varepsilon_m)$ to de note the array of signs in \Cref{signedremovalsubsection}; here, we use slightly variant notation and indexing.

\subsection{Construction of involution of quiver varieties} Consider the following involution on the representation space $M(v,w)$.
\begin{equation}\label{Thetadef}
    \begin{aligned}
      \Theta\colon  M(v,w) &\to M(v,w) \\
      (a_i,b_i,p_r,q_r)&\mapsto (-a_i,b_i,-\epsilon_rp_r,\epsilon_rq_r)
    \end{aligned}
\end{equation}
It is easy to check that $\Theta^2=\id$. Recall the symplectic form defined in \eqref{quiversymform}, we have $\omega(\Theta(\cdot),\Theta(\cdot))=-\omega(\cdot,\cdot)$. Therefore, $\Theta$ is anti-symplectic involution of $M(v,w)$.


\begin{proposition}\label{thetaQdescent}
\begin{equation}\label{thetaQdef}
    \begin{aligned}
      \theta_Q\colon  \hM_0(v,w) &\to \hM_0(v,w) \\
      [a_i,b_i,p_i,q_i]&\mapsto [-a_i,b_i,-p_i\epsilon_i,\epsilon_iq_i]
    \end{aligned}
\end{equation}
is an anti-Poisson involution.

\end{proposition}
\begin{proof}
The anti-symplectic involution $\Theta\colon M(v,w)\to M(v,w)$ defined in \eqref{Thetadef} preserves the fiber $\Lambda^{-1}(0)$ and commutes with $\GL(v)$-action. Therefore $\Theta$ descends to an anti-Poisson involution $\theta_Q$ of $\hM_0(v,w):=\Lambda^{-1}(0)\gitquo\GL(v)$.

\end{proof}

Recall the framing summands $F_r,\ r=1,2,3$ and the vertices that they are attaching to
\[
i_1=1,\ i_2=n,\ i_3=m-1.
\]
We have $\dim F_r=1$. Define $D_r\colon \oplus_{i'=1}^{i_r}F_r^{(i')}\to \oplus_{i'=1}^{i_r}F_r^{(i')}$ as
\[
D_r=\epsilon_r\diag\{1,-1,\cdots,(-1)^{i_r-1}\}
\]
which is a $i_r\times i_r$ matrix. We have $D=\bigoplus_{r=1}^3D_r\colon \widetilde{W}\to \widetilde{W}$. By \eqref{sigmadef}, we have 
\[
\sigma=\Ad(D),\qquad \theta=-\Ad(D).
\]
A (block-wise) matrix representative of $D$ is given by
\begin{equation}\label{Dblock}
    D=
\begin{pNiceArray}{c|c|c}[first-row,last-col,    code-for-first-row=\scriptstyle,
    code-for-last-col=\scriptstyle]
 1  &   n    & m-1 &   \\
 \epsilon_1 &  &  & \quad 1 \\ \hline
  & \begin{matrix}
    \epsilon_2 &  &  & \\
    & -\epsilon_2 & & \\
    & & \ddots & \\
    & & & (-1)^{n-1}\epsilon_2
\end{matrix} & & \quad n \\ \hline
 &  & \begin{matrix}
    \epsilon_{3} &  &  & \\
    & -\epsilon_{3} & & \\
    & & \ddots & \\
   & & & (-1)^{m-2}\epsilon_{3}
\end{matrix} & \quad m-1
\end{pNiceArray},
\end{equation}
where empty entries are $0$.


Recall the closed embeeing $\Phi$ defined in \eqref{phidef}
\begin{equation*}
      \begin{aligned}
        \Phi\colon \Lambda^{-1}(0)&\hookrightarrow T_{\mu}  \\
        (a,b,q,p)&\mapsto X=\Phi(a,b,p,q),
        \end{aligned}
\end{equation*}
and the Mirkovi\'c--Vybornov isomorphism   $\phi:\hM_0(v,w)\xrightarrow[]{\sim} T_{\lambda,\mu}$ in \Cref{MVisothm}.

Recall $\Theta\colon M(v,w)\to M(v,w)$ defined in \eqref{Thetadef} and its descent $\theta_Q\colon\hM_0(v,w)\to\hM_0(v,w)$ as constructed in \Cref{thetaQdescent}.

\begin{theorem}\label{mainthm}
We have $\Phi\circ\Theta=\theta\circ\Phi$ where $\Theta$ is defined in \eqref{Thetadef}. It follows that $\phi\circ\theta_Q=\theta\circ\phi$.

\end{theorem}
\begin{proof}

By \eqref{Xijdef}, we have

\begin{equation}\label{PhiX}
\setlength{\arraycolsep}{3pt}
\setlength{\arrayrulewidth}{0.3pt}
\renewcommand{\arraystretch}{1.2}
 \Phi\big((a,b,p,q)\big)=X=\begin{pNiceArray}{c|ccccc|ccccccc}[
    first-row,last-col,
    code-for-first-row=\scriptstyle,
    code-for-last-col=\scriptstyle
]
1 & \multicolumn{5}{c}{n}
  & \multicolumn{7}{c}{m-1} & \\

{\color{blue} z_1}
 & {\color{blue} y_1} & 0 & \cdots & & 0
 & {\color{blue} y_3} & 0 & \cdots & & & & 0
 & \quad 1 \\ \hline

0
 & 0 & 1 & & & 0
 & 0 & \cdots & 0 & 0 & 0 & \cdots & 0
 & \\

 & & \ddots & \ddots & &
 & & & & & & &
 & \\

\vdots
 & & & \ddots & \ddots &
 & \vdots & & \vdots & \vdots & \vdots & & \vdots
 & \quad n \\

0
 & 0 & & & 0 & 1
 & 0 & \cdots & 0 & 0 & 0 & \cdots & 0
 & \\

{\color{blue} x_1}
 & * & \cdots & \cdots & * & {\color{blue} -(z_1+z_2)}
 & * & \cdots & * 
 & \underset{\scriptscriptstyle {\color{blue} n\text{-th}}}{{\color{blue}y_2}}
 & 0 & \cdots & 0
 & \\ \hline

0
 & 0 & 0 & \cdots & & 0
 & 0 & 1 & & & & & 0
 & \\

 & & & & &
 & & \ddots & \ddots & & & &
 & \\

\vdots
 & \vdots & \vdots & & & \vdots
 & & & \ddots & \ddots & & &
 & \quad m-1 \\

0
 & 0 & 0 & \cdots & & 0
 & 0 & & & & & 0 & 1
 & \\

{\color{blue} x_3}
 & * & \cdots & \cdots & * & {\color{blue} x_2}
 & * & \cdots & \cdots & \cdots & \cdots & * & {\color{blue} z_2}
 &
\end{pNiceArray},
\end{equation}
where lower bottom nonzero entries $x_i,y_j,z_r$ colored in blue in each block are defined in \eqref{xyzdef}.



An entry $\big((X_{rs})_{i'j'}$ refers to the $(i',j')$-entry in the block $X_{rs}$. We have $1\leq i'\leq i_r,\ 1\leq j'\leq i_s$. Recall from blockwise matrix representative of $D$ given in \eqref{Dblock}, we have
\begin{equation}\label{coordinatesign}
    \begin{aligned}
      \theta\big((X_{rs})_{i'j'}\big)=-\Ad(D)\big((X_{rs})_{i'j'}\big)&=(-1)(-1)^{i'-1}\epsilon_r(-1)^{j'-1}\epsilon_s (X_{rs})_{ij'} \\
        &=(-1)^{i'-j'-1}\epsilon_r\epsilon_s (X_{rs})_{i'j'} \\
    \end{aligned}
\end{equation}

Hence, the constant superdiagonal entries in $(X_{rr})_{i',i'+1},\ 1\leq i'\leq i_r$ in \eqref{PhiX} are fixed by $\theta$; the zero entries remain zero after applying $\theta$. The interesting entries $(X_{rs})_{i'j'}$, i.e. nozneros, non-$1$'s, are located in $i'=i_r$, and they are given by the ``boot-shaped'' path $(X_{rs})_{i_rj'}=q_{F_r\la j'}p_{j'\la F_s}$. Using the definition of $\Theta$ in \eqref{Thetadef}, we compute that \begin{equation}\label{Thetaboot}
\begin{aligned}
    \Theta(q_{F_r\la j'}p_{j'\la F_s})&=\Theta(q_ra_{i_r-1}\cdots a_{j'}b_{j'}\cdots b_{i_s-1}p_s)\\
    &=(-1)(-1)^{i_r-j'}\epsilon_r\epsilon_sq_ra_{i_r-1}\cdots a_{j'}b_{j'}\cdots b_{i_s-1}p_s\\
    &=(-1)^{i_r-j'+1}\epsilon_r\epsilon_sq_{F_r\la j'}p_{j'\la F_s}
\end{aligned}
\end{equation}



Combining \eqref{coordinatesign} and \eqref{Thetaboot}, we obtain that $\Phi\circ\Theta=\theta\circ\Phi$. As we commented around \eqref{m0T}, the morphism $\Phi$ is $\GL(v)$-invariant, and it descends Mirkovi\'c--Vybornov isomorphism   $\phi:\hM_0(v,w)\xrightarrow[]{\sim} T_{\lambda,\mu}$ in \Cref{MVisothm}.
By definition 
\[
\phi\circ\theta_Q([a,b,p,q]):=\Phi\circ\Theta(a,b,p,q)=\theta\circ\Phi(a,b,p,q)=\theta\circ\phi([a,b,p,q]).
\]
Therefore, $\phi\circ\theta_Q=\theta\circ\phi$.
\end{proof}

\subsection{Description of the fixed-point locus}

We give a description of the anti-Poisson fixed-point loci $T_{\lambda,\mu}^{\theta}$ in this section. The signed Young diagram $\bmu=(\mu,\epsilon)$ is represented by the following Young tableaux.
\begin{equation}\label{emuYoung}
e_{\mu}=\begin{ytableau}
\epsilon_3 & \minus\epsilon_3 & \epsilon_3 & \minus\epsilon_3 & \cdots & \cdots & \cdots \\
\epsilon_2 & \minus\epsilon_2 & \epsilon_2 & \minus\epsilon_2 & \cdots \\
\epsilon_1
\end{ytableau}
\end{equation}

Recall we dfined $M_{\lambda,\mu}$ in \eqref{Mdef}. Set 
\begin{equation}\label{barMdef}   \bar{M}_{\lambda,\mu}:=M_{\lambda,\mu}\big|_{z_1=z_2=0}=\begin{pmatrix}
        0&y_1&y_3\\
        x_1&0&y_2\\
        x_3&x_2&0
      \end{pmatrix}.
\end{equation}
We consider the ideal $J\subset\C[\hM_0(v,w)]$.
\begin{equation}\label{Jidealdef}
J:=\begin{pmatrix}
     \big(1-(-1)^{n}\epsilon_1\epsilon_2\big)x_1, & (1+\epsilon_1\epsilon_2)y_1 \\
    \big(1-(-1)^{m-n}\epsilon_2\epsilon_3\big)x_2, & (1+\epsilon_2\epsilon_3)y_2 \\
    \big(1-(-1)^{m-1}\epsilon_1\epsilon_3\big)x_3, & (1+\epsilon_1\epsilon_3)y_3
\end{pmatrix}
\end{equation}

\begin{proposition}\label{fixedptring}
Let $\lambda=(m,n)>\mu=(m-1,n,1)$ with the signed Young diagram in \eqref{emuYoung}. Then we have
\begin{equation}
T_{\lambda,\mu}^{\theta}\simeq\hM_0(v,w)^{\theta_Q}=\Spec\C[\bar{M}_{\lambda,\mu}]/(I_2(\bar{M}_{\lambda,\mu}),J),
\end{equation}
\end{proposition}
\begin{proof}

According to \Cref{mainthm}, we have
\[
T_{\lambda,\mu}^{\theta}\simeq\hM_0(v,w)^{\theta_Q}.
\]

According to the definition of $x_i,y_j,z_r$ \eqref{xyzdef} and \eqref{Thetaboot}, we have
    \begin{equation*}
\begin{aligned}
\theta_Q(z_r)&=-z_r,\qquad r=1,2,\\
\theta_Q(x_1)&=(-1)^n\epsilon_1\epsilon_2x_1,
&\theta_Q(y_1)&=-\epsilon_1\epsilon_2y_1,\\
\theta_Q(x_2)&=(-1)^{m-n}\epsilon_2\epsilon_3x_2,
&\theta_Q(y_2)&=-\epsilon_2\epsilon_3y_2,\\
\theta_Q(x_3)&=(-1)^{m-1}\epsilon_1\epsilon_3x_3,
&\theta_Q(y_3)&=-\epsilon_1\epsilon_3y_3.
\end{aligned}
    \end{equation*}

Define
\[
\begin{aligned}
    \tilde{J}:&=(\Theta(f)-f|f\in\C[\hM_0(v,w)]) \\
    &=\begin{pmatrix}
    \big( z_1-\Theta(z_1), & z_2-\Theta(z_2) \\
    \big( x_1-\Theta(x_1), & y_1-\Theta(y_1) \\
    \big(x_2-\Theta(x_2), & y_2-\Theta(y_2)\\
    \big(x_3-\Theta(x_3), & y_3-\Theta(y_3)\\
\end{pmatrix}\\
    &=\begin{pmatrix}
    z_1 & z_2 \\
   \big(1-(-1)^n\epsilon_1\epsilon_2\big)x_1, & (1+\epsilon_1\epsilon_2)y_1 \\
    \big(1-(-1)^{m-n}\epsilon_2\epsilon_{3}\big)x_2, & (1+\epsilon_2\epsilon_{3})y_2 \\
    \big(1-(-1)^{m-1}\epsilon_1\epsilon_{3}\big)x_3, & (1+\epsilon_1\epsilon_{3})y_3.
\end{pmatrix}
\end{aligned}
\]
We have 
    \begin{equation}
    \begin{aligned}
        \C[\hM_0(v,w)^{\theta_Q}]&:=\C[\hM_0(v,w)]/\tilde{J} \\
        &=\C[x_1,x_2,x_3,y_1,y_2,y_3,z_1,z_2]/(I_2(M_{\lambda,\mu}),\tilde{J}) \\
        &=\C[x_1,x_2,x_3,y_1,y_2,y_3,z_1,z_2]/(I_2(M_{\lambda,\mu}),J,z_1,z_2) \\
        &=\C[x_1,x_2,x_3,y_1,y_2,y_3]/(I_2(\bar{M}_{\lambda,\mu}),J), \\
    \end{aligned}
    \end{equation}
where we used $\tilde{J}=J+(z_1,z_2)$.
\end{proof}

\subsection{Classification of fixed-point locus} We give a classification of $T_{\lambda,\mu}^{\theta}=T_{\mu}\cap\bO_{\lambda}\cap\hp$ for $\lambda=(m,n)>\mu=(m-1,n,1)$ and all compatible $\theta$'s, using \Cref{fixedptring}. We consider the following rings. 

\begin{itemize}
    \item $R_1:=\C[x,y]/(xy)$. We have $\Spec R_1=\C\cup_{\pt}\C$, the union of two affine lines meeting at a point.
    \item $R_2:=\C[x,y,z,u]/(x,y)(z,u)$. We have $\Spec R_2=\C^2\cup_{\pt}\C^2$, the union of two affine planes meeting at a point.
    \item $R_3:=\C[x,y,z,u]/(xy,xz,yz,uz)$. Note that $(xy,xz,yz,uz)=(x,z)\cap(y,z)\cap(x,y,u)$. Therefore $\Spec R_4$ is the union of two affine planes and one affine line. We depict the stratification of $K$-orbits in $\hp$ of $\Spec R_3$ in \Cref{R3stratification}.
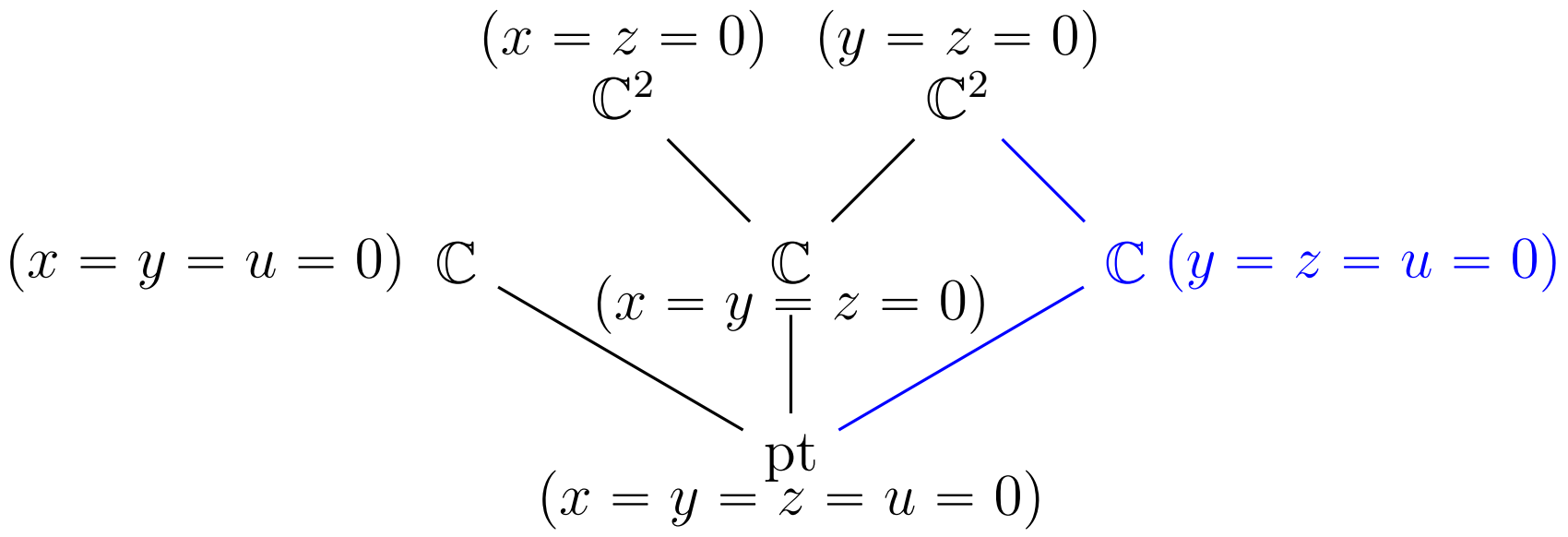
\begin{figure}[ht]
    \centering
   \begin{tikzpicture}[line width=0.6pt]
    \node[align=center] (b1) at (0,1.6)
      {$(x=z=0)$};
    \node[align=center] (b) at (0,1.2)
      {$\C^2$};
    \node[align=center] (c1) at (2.4,1.6)
      {$(y=z=0)$};
    \node[align=center] (c) at (2.4,1.2)
      {$\C^2$};
    \node[align=center] (d1) at (-3,0)
      {$(x=y=u=0)$};
    \node[align=center] (d) at (-1.2,0)
      {$\C$};
    \node[align=center] (e1) at (1.2,-0.3)
      {$(x=y=z=0)$};
    \node[align=center] (e) at (1.2,0)
      {$\C$};
    \node[align=center] (a1) at (5.3,0) {\textcolor{blue}{$(y=z=u=0)$}};
    \node[align=center] (a) at (3.6,0)
      {\textcolor{blue}{$\C$}};
    \node[align=center] (d1) at (1.2,-1.7)
      {$(x=y=z=u=0)$};
    \node[align=center] (f) at (1.2,-1.4)
      {pt};
    \draw (b)--(e); \draw[blue] (a)--(c); \draw (c)--(e);
    \draw (d)--(f); \draw (1.2,-0.375)--(f); \draw[blue] (a)--(f);
  \end{tikzpicture}
    \caption{Stratification of $\Spec R_3=\Spec\C[x,y,z,u]/(xy,xz,yz,uz)$}
    \label{R3stratification}
\end{figure}
Note that the component $\C=(y=z=u=0)$ colored in blue part only appear when $n>1$.

    \item $R_4:=\C[x,y,z,u]/(xu,yz,zu)$. Note that $(xu,yz,zu)=(x,z)\cap(z,u)\cap(y,u)$. Therefore $\Spec R_4$ is the union of three affine planes. We depict the stratification of $K$-orbits in $\hp$ of $\Spec R_4$ in \Cref{R4stratification}.
\begin{figure}[ht]
    \centering
   \begin{tikzpicture}[line width=0.6pt]
    \node[align=center] (a1) at (-2.4,1.6)
      {$(x=z=0)$};
    \node[align=center] (a) at (-2.4,1.2)
      {$\C^2$};
    \node[align=center] (b1) at (0,1.6)
      {$(z=u=0)$};
    \node[align=center] (b) at (0,1.2)
      {$\C^2$};
    \node[align=center] (c1) at (2.4,1.6)
      {$(y=u=0)$};
    \node[align=center] (c) at (2.4,1.2)
      {$\C^2$};
    \node[align=center] (d1) at (-3,0)
      {$(x=z=u=0)$};
    \node[align=center] (d) at (-1.2,0)
      {$\C$};
    \node[align=center] (e1) at (3,0)
      {$(z=u=y=0)$};
    \node[align=center] (e) at (1.2,0)
      {$\C$};
    \node[align=center] (d1) at (0,-1.6)
      {$(x=y=z=u=0)$};
    \node[align=center] (f) at (0,-1.2)
      {pt};
    \draw (a)--(d); \draw (b)--(d); \draw (b)--(e); \draw (c)--(e);
    \draw (d)--(f); \draw (e)--(f);
  \end{tikzpicture}
    \caption{Stratification of $\Spec R_4=\Spec\C[x,y,z,u]/(xu,yz,zu)$}
    \label{R4stratification}
\end{figure}
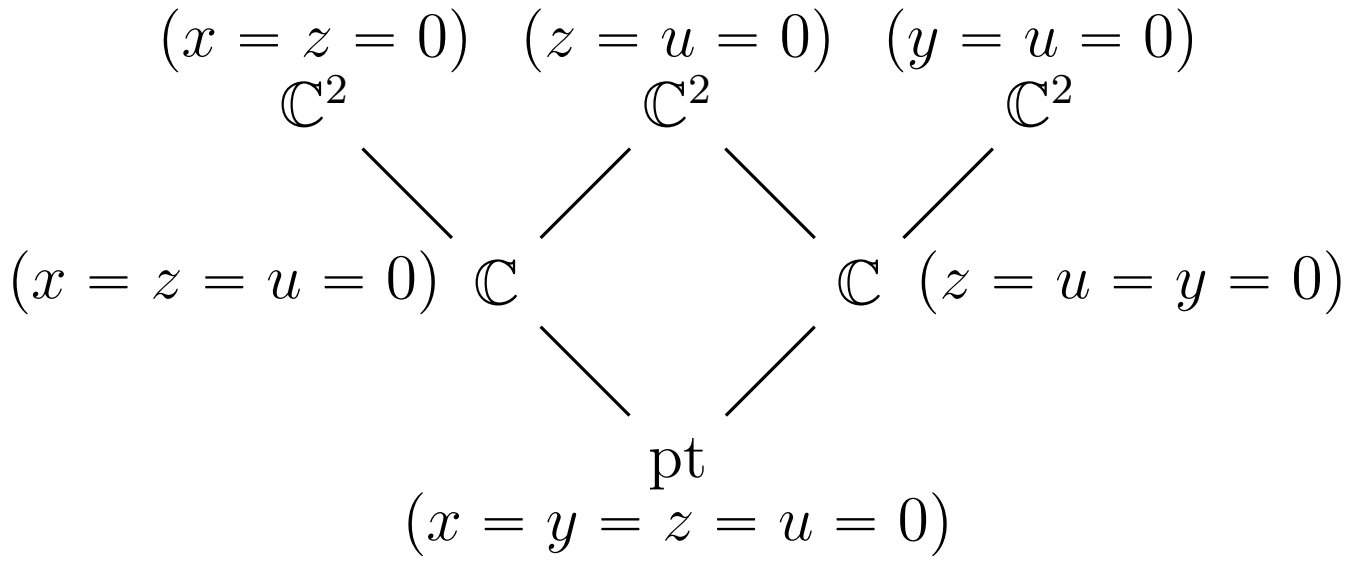
\end{itemize}


Recall that $\lambda=(m,n)>\mu=(m-1,n,1)$ are partitions of $N$. Recall the diagonal matrix $D$ defined in \eqref{Dblock}. Let 
$(p,q)$ be a signature such that $D$ is conjugate to $\diag\{I_p,-I_q\}$. We have $p+q=N$. The first column of the signed Young diagram $\bmu=(\mu,\epsilon)$ is given by $\epsilon=(\epsilon_3,\epsilon_2,\epsilon_1)$ as in \eqref{emuYoung}.

Recall the matrix $\bar{M}_{\lambda,\mu}$ defined in \eqref{barMdef} and the ideal $J$ defined in \eqref{Jidealdef}. Define 
\begin{equation}
\bar{\bar{M}}_{\lambda,\mu}:=\bar{M}_{\lambda,\mu}\text{ mod }J.
\end{equation}
By \Cref{fixedptring}, we have that 
    \begin{equation}
    T_{\lambda,\mu}^{\theta}=\Spec\C[\bar{\bar{M}}_{\lambda,\mu}]/I_2(\bar{\bar M}_{\lambda,\mu}).
\end{equation} 
According to \eqref{fixedptring}, the parities of $m$ and $n$ are needed to determine $T_{\lambda,\mu}^{\theta}$. We summarize the classification of the fixed-point loci $T_{\lambda,\mu}^{\theta}$ in \Cref{fixedlocitable}.

\begin{longtable}{cc|c|c|Sc|c}
\caption{Classification of the fixed-point loci $T_{\lambda,\mu}^\theta$.}
\label{fixedlocitable}\\

\hline
$m$ & $n$ &
$(\epsilon_{3},\epsilon_2,\epsilon_{1})$
& signature $(p,q)$ & $\bar{\bar M}_{\lambda,\mu}$ & $T_{\lambda,\mu}^\theta$ \\
\hline
\endfirsthead

\multicolumn{5}{c}{\tablename\ \thetable\ (continued)}\\
\hline
$m$ & $n$ & $(\epsilon_{3},\epsilon_2,\epsilon_{1})$
& signature $(p,q)$ & $\bar{\bar M}_{\lambda,\mu}$ & $T_{\lambda,\mu}^\theta$ \\
\hline
\endhead

\multicolumn{5}{r}{\footnotesize Continued on the next page}\\
\endfoot

\endlastfoot

\multirow{1}{*}{odd}
& \multirow{1}{*}{odd}
& $(+,+,+)$ & $(k+2,k)$ & $\begin{pmatrix}
        0&0&0\\
        0&0&0\\
        x_3&x_2&0
\end{pmatrix}$ & $\mathbb C^2$ \\* \cline{3-6}
& & $(-,+,+)$ & $(k+2,k)$ & $\begin{pmatrix}
        0&0&y_3\\
        0&0&y_2\\
        0&0&0
\end{pmatrix}$  & $\mathbb C^2$ \\* \cline{3-6}
& & $(+,+,-)$ & $(k,k)$ & $\begin{pmatrix}
        0&y_1&y_3\\
        x_1&0&0\\
        0&x_2&0
\end{pmatrix}$ & $\Spec R_3$ \\* \cline{3-6}
& & $(-,+,-)$ & $(k,k)$ & $\begin{pmatrix}
        0&y_1&0\\
        x_1&0&y_2\\
        x_3&0&0
\end{pmatrix}$ & $\Spec R_3$ \\* \cline{3-6}
\hline

\multirow{1}{*}{odd}
& \multirow{1}{*}{even}
& $(+,+,+)$ & $(k+1,k)$ & $\begin{pmatrix}
        0&0&0\\
        x_1&0&0\\
        x_3&0&0
\end{pmatrix}$ & $\C^2$ \\* \cline{3-6}
& & $(-,-,+)$ & $(k+1,k)$ & $\begin{pmatrix}
        0&y_1&y_3\\
        0&0&0\\
        0&0&0
\end{pmatrix}$ & $\C^2$ \\* \cline{3-6}
& & $(+,-,+)$ & $(k+1,k)$ & $\begin{pmatrix}
        0&y_1&0\\
        0&0&y_2\\
        x_3&x_2&0
\end{pmatrix}$ & $\Spec R_3$ \\* \cline{3-6}
& & $(-,+,+)$ & $(k+1,k)$ & $\begin{pmatrix}
        0&0&y_3\\
        x_1&0&y_2\\
        0&x_2&0
\end{pmatrix}$ & $\Spec R_3$ \\* \cline{3-6}
\hline

\multirow{1}{*}{even}
& \multirow{1}{*}{odd}
& $(+,+,+)$ & $(k+3,k)$ & $0$ & $\pt$ \\* \cline{3-6}
& & $(+,+,-)$ & $(k+1,k)$ & $\begin{pmatrix}
        0&y_1&y_3\\
        x_1&0&0\\
        x_3&0&0
\end{pmatrix}$
    & $\Spec R_2$ \\* \cline{3-6}
& & $(-,+,+)$ & $(k+1,k)$
   & $\begin{pmatrix}
        0&0&y_3\\
        0&0&y_2\\
        x_3&x_2&0
\end{pmatrix}$ & $\Spec R_2$ \\* \cline{3-6}
& & $(+,-,+)$ & $(k+1,k)$ &
   $\begin{pmatrix}
        0&y_1&0\\
        x_1&0&y_2\\
        0&x_2&0
\end{pmatrix}$ & $\Spec R_2$ \\* \cline{3-6}
\hline

\multirow{1}{*}{even}
& \multirow{1}{*}{even}
& $(+,+,+)$ & $(k+2,k)$ & $\begin{pmatrix}
        0&0&0\\
        x_1&0&0\\
        0&x_2&0
\end{pmatrix}$& $\Spec R_1$ \\* \cline{3-6}
& & $(+,-,+)$ & $(k+2,k)$ & $\begin{pmatrix}
        0&y_1&0\\
        0&0&y_2\\
        0&0&0
\end{pmatrix}$  & $\Spec R_1$ \\* \cline{3-6}
& & $(+,+,-)$ & $(k,k)$ & $\begin{pmatrix}
        0&y_1&y_3\\
        0&0&0\\
        x_3&x_2&0
\end{pmatrix}$ & $\Spec R_4$ \\* \cline{3-6}
& & $(+,-,-)$ & $(k,k)$ & $\begin{pmatrix}
        0&0&y_3\\
        x_1&0&y_2\\
        x_3&0&0
\end{pmatrix}$ & $\Spec R_4$ \\* \cline{3-6}
\hline
\end{longtable}

\begin{remark}
\begin{enumerate}
    \item All fixed-point schemes in \Cref{fixedlocitable} are reduced, according to their defining ideals.
    \item Note that for $-\epsilon=(-\epsilon_3,-\epsilon_2,-\epsilon_1)$ and $\epsilon=(\epsilon_3,\epsilon_2,\epsilon_1)$, the fixed-point loci $T_{\lambda,\mu}^{\theta}$ are isomorphic (cf. the defining equation of the ideal $J$ in \eqref{Jidealdef}). 
    Therefore, we omitted half of the sign choices of $\epsilon$ in \Cref{fixedlocitable}.
\end{enumerate}
\end{remark}

\printbibliography

@article{Nakajima25,
  title={Instantons on {ALE} spaces for classical groups, involutions on quiver varieties, and quantum symmetric pairs},
  author={Nakajima, H.},
  journal={Preprint}, 
  archivePrefix={arXiv},
eprint={2510.13007},
  year={2025}
}

@article {Kronheimer,
    AUTHOR = {Kronheimer, P. B.},
     TITLE = {The construction of {ALE} spaces as hyper-{K}\"ahler
              quotients},
   JOURNAL = {J. Differential Geom.},
  FJOURNAL = {Journal of Differential Geometry},
    VOLUME = {29},
      YEAR = {1989},
    NUMBER = {3},
     PAGES = {665--683},
      ISSN = {0022-040X,1945-743X},
}

@book {QingLiu,
    AUTHOR = {Liu, Q.},
     TITLE = {Algebraic geometry and arithmetic curves},
    SERIES = {Oxford Graduate Texts in Mathematics},
    VOLUME = {6},
      NOTE = {Translated from the French by Reinie Ern\'e,
              Oxford Science Publications},
 PUBLISHER = {Oxford University Press, Oxford},
      YEAR = {2002},
     PAGES = {xvi+576},
}

@article {WWYquantumMV,
    AUTHOR = {Webster, B. and Weekes, A. and Yacobi, O.},
     TITLE = {A quantum {M}irkovi\'c-{V}ybornov isomorphism},
   JOURNAL = {Represent. Theory},
  FJOURNAL = {Representation Theory. An Electronic Journal of the American
              Mathematical Society},
    VOLUME = {24},
      YEAR = {2020},
     PAGES = {38--84},
}

@article{quiverdim4,
  title={Nakajima quiver varieties in dimension four},
  author={Lewis, S. and Shlykov, P.},
  journal={Preprint}, 
  archivePrefix={arXiv},
eprint={2510.15160},
  year={2025}
}

@article {Nagaokahypertoric,
    AUTHOR = {Nagaoka, T.},
     TITLE = {The universal {P}oisson deformation of hypertoric varieties
              and some classification results},
   JOURNAL = {Pacific J. Math.},
  FJOURNAL = {Pacific Journal of Mathematics},
    VOLUME = {313},
      YEAR = {2021},
    NUMBER = {2},
     PAGES = {459--508},
}

@article {Hulift,
    AUTHOR = {Hu, M.},
     TITLE = {On {C}ertain {L}agrangian {S}ubvarieties in {M}inimal
              {R}esolutions of {K}leinian {S}ingularities},
   JOURNAL = {Transform. Groups},
  FJOURNAL = {Transformation Groups},
      VOLUME = {31},
      YEAR = {2026},
    NUMBER = {4},
     PAGES = {4111--4186}
}

@article {Sekiguchi,
    AUTHOR = {Sekiguchi, J.},
     TITLE = {The nilpotent subvariety of the vector space associated to a
              symmetric pair},
   JOURNAL = {Publ. Res. Inst. Math. Sci.},
  FJOURNAL = {Kyoto University. Research Institute for Mathematical
              Sciences. Publications},
    VOLUME = {20},
      YEAR = {1984},
    NUMBER = {1},
     PAGES = {155--212},
}

@article{DMB25,
  title={Hodge theory, intertwining functors, and the Orbit Method for real reductive groups},
  author={Davis, D. and Mason-Brown, L.},
  journal={Preprint},
  archivePrefix={arXiv},
  eprint={2503.14794},
  year={2025}
}

@article {MBMalgebra,
    AUTHOR = {Mason-Brown, L. and Matvieievskyi, D.},
     TITLE = {Unipotent ideals for spin and exceptional groups},
   JOURNAL = {J. Algebra},
  FJOURNAL = {Journal of Algebra},
    VOLUME = {615},
      YEAR = {2023},
     PAGES = {358--454},
}

@article{LosevYu,
  title={On Harish-Chandra modules over quantizations of nilpotent orbits},
  author={Losev, I. and Yu, S.},
      journal = {Preprint},
archivePrefix = {arXiv},
       eprint = {2309.11191},
         year = {2023},
}

@incollection {Vogan,
    AUTHOR = {Vogan, Jr., D. A.},
     TITLE = {Associated varieties and unipotent representations},
 BOOKTITLE = {Harmonic analysis on reductive groups},
    SERIES = {Progr. Math.},
    VOLUME = {101},
     PAGES = {315--388},
 PUBLISHER = {Birkh\"auser Boston, Boston, MA},
      YEAR = {1991},
}

@book{LLDunipotent,
  author    = {Losev, I. and Mason-Brown, L. and Matvieievskyi, D.},
  title     = {Unipotent Ideals and Harish-Chandra Bimodules},
  series    = {Annals of Mathematics Studies},
  volume    = {225},
  publisher = {Princeton University Press},
  year      = {2027},
  note      = {Forthcoming},
}

@article {Henderson,
    AUTHOR = {Henderson, A.},
     TITLE = {Singularities of nilpotent orbit closures},
   JOURNAL = {Rev. Roumaine Math. Pures Appl.},
  FJOURNAL = {Revue Roumaine de Math\'ematiques Pures et Appliqu\'ees.
              Romanian Journal of Pure and Applied Mathematics},
    VOLUME = {60},
      YEAR = {2015},
    NUMBER = {4},
     PAGES = {441--469},
}

@article {Maffei,
    AUTHOR = {Maffei, A.},
     TITLE = {Quiver varieties of type {A}},
   JOURNAL = {Comment. Math. Helv.},
  FJOURNAL = {Commentarii Mathematici Helvetici. A Journal of the Swiss
              Mathematical Society},
    VOLUME = {80},
      YEAR = {2005},
    NUMBER = {1},
     PAGES = {1--27},
}

@book{slodowy1980simple,
	title={Simple Singularities and Simple Algebraic Groups},
	author={Slodowy, P.},
	year={1980},
	publisher={Springer Science \& Business Media},
    YEAR = {1980},
     PAGES = {x+175},
}

@book {ACGHcurve,
    AUTHOR = {Arbarello, E. and Cornalba, M. and Griffiths, P. A. and
              Harris, J.},
     TITLE = {Geometry of algebraic curves. {V}ol. {I}},
    SERIES = {Grundlehren der mathematischen Wissenschaften [Fundamental
              Principles of Mathematical Sciences]},
    VOLUME = {267},
 PUBLISHER = {Springer-Verlag, New York},
      YEAR = {1985},
     PAGES = {xvi+386},
}

@article {MVComparison,
    AUTHOR = {Mirkovi\'c, I. and Vybornov, M.},
     TITLE = {Comparison of quiver varieties, loop {G}rassmannians and
              nilpotent cones in type {$A$}},
      NOTE = {With an appendix by V. Krylov},
   JOURNAL = {Adv. Math.},
  FJOURNAL = {Advances in Mathematics},
    VOLUME = {407},
      YEAR = {2022},
     PAGES = {Paper No. 108397, 54},
}

@book {CMnilp,
    AUTHOR = {Collingwood, David H. and McGovern, William M.},
     TITLE = {Nilpotent orbits in semisimple {L}ie algebras},
    SERIES = {Van Nostrand Reinhold Mathematics Series},
 PUBLISHER = {Van Nostrand Reinhold Co., New York},
      YEAR = {1993},
     PAGES = {xiv+186},
}

@article {KPnormal,
    AUTHOR = {Kraft, H. and Procesi, C.},
     TITLE = {Closures of conjugacy classes of matrices are normal},
   JOURNAL = {Invent. Math.},
  FJOURNAL = {Inventiones Mathematicae},
    VOLUME = {53},
      YEAR = {1979},
    NUMBER = {3},
     PAGES = {227--247},
      ISSN = {0020-9910,1432-1297},
}

@article {KPminimalGLn,
    AUTHOR = {Kraft, Hanspeter and Procesi, Claudio},
     TITLE = {Minimal singularities in {${\rm GL}\sb{n}$}},
   JOURNAL = {Invent. Math.},
  FJOURNAL = {Inventiones Mathematicae},
    VOLUME = {62},
      YEAR = {1981},
    NUMBER = {3},
     PAGES = {503--515},
}

@article {Li19,
    AUTHOR = {Li, Yiqiang},
     TITLE = {Quiver varieties and symmetric pairs},
   JOURNAL = {Represent. Theory},
  FJOURNAL = {Representation Theory. An Electronic Journal of the American
              Mathematical Society},
    VOLUME = {23},
      YEAR = {2019},
     PAGES = {1--56},
}

\end{document}